\documentclass[11pt]{article}
\usepackage[a4paper,margin=28mm]{geometry}
\usepackage[T1]{fontenc}
\usepackage{lmodern}
\usepackage{amsmath,amssymb,mathtools,bm}
\usepackage{mathrsfs,microtype}
\usepackage{breqn}
\usepackage{amsthm}
\usepackage{booktabs,array}
\usepackage[hidelinks]{hyperref}
\usepackage[numbers,sort&compress]{natbib}
\usepackage{authblk}
\DeclareMathAlphabet{\mathcal}{OMS}{cmsy}{m}{n}
\SetMathAlphabet{\mathcal}{bold}{OMS}{cmsy}{b}{n}
\theoremstyle{plain}
\newtheorem{theorem}{Theorem}[section]
\newtheorem{proposition}[theorem]{Proposition}

\theoremstyle{definition}

\theoremstyle{remark}

\newcommand{\ii}{\mathrm i}
\newcommand{\ee}{\mathrm e}
\newcommand{\dd}{\mathrm d}
\newcommand{\RE}{\operatorname{Re}}
\newcommand{\IM}{\operatorname{Im}}
\newcommand{\Log}{\operatorname{Log}}
\newcommand{\Arg}{\operatorname{Arg}}
\newcommand{\PV}{\operatorname{PV}}
\newcommand{\Res}{\operatorname{Res}}

\newcommand{\sech}{\operatorname{sech}}
\newcommand{\Disc}{\operatorname{Disc}}

\makeatletter
\newcommand*{\defeq}{\mathrel{\rlap{\raisebox{0.3ex}{$\m@th\cdot$}}\raisebox{-0.3ex}{$\m@th\cdot$}}=}
\makeatother
\hypersetup{pdftitle={Analytic Umbral Reconstruction beyond Gevrey Classes: The 5-2 Habiro Series},pdfauthor={Roberto Ricci}}
\begin{document}
\title{Analytic Umbral Reconstruction and Semiclassical Analysis of the $5_2^-$ Habiro Series}
\author{Roberto Ricci\footnote{E-mail: roberto.ricci@enea.it}}
\affil[1]{ENEA, Nuclear Department NUC-DTT, Frascati Research Center, Via E. Fermi 45, 00044 Frascati (Rome), Italy}
\setcounter{Maxaffil}{0}
\renewcommand\Affilfont{\itshape\small}
\date{}
\maketitle
\begin{abstract}
For generic colour at fixed $0<q<1$, the Habiro interpolation
series of the twist knot $5_2^-$ has quadratic exponential
coefficient growth and lies outside every finite Gevrey class.
We reconstruct it in the Analytic Umbral Framework through an
entire auxiliary coefficient clock with a positive moment
representation. A normalized right tail and one inverse moment
select the density within a specified boundary class.
The auxiliary completion preserves its exact $q$-difference
equation and has a logarithmic-Gaussian truncation bound.
A colour transform then yields a completion that recovers the
coloured Jones polynomials at positive integer colours.
Its exact carrier is the bare inverse Mellin transform of the
coloured clock on a sector of the logarithmic covering.
The positive-ray restriction is the normalized lateral
difference. This nonperturbative aggregate is obtained before
any decomposition into exponential contributions.
For $q=\ee^{-h}$ as $h\to0^+$, we prove uniform factorial
Melvin--Morton--Rozansky remainder estimates on an explicit
joint domain, including both lateral values at $z=1$.
After extraction of an exact theta factor, the carrier at
real scaled colour reduces to a Gaussian integral with
exponentially controlled relative error. Its saddle yields
the deformed flat-connection curve and Hessian. At zero
scaled colour, an all-orders identity relates the normalized
carrier fluctuation series to that of a convergent $q$-series.
\end{abstract}

\section{Introduction}\label{sec:introduction}

The coloured Jones polynomials connect knot theory to quantum field theory: with a specified normalization and framing, they are obtained from Wilson-loop expectations in Chern--Simons gauge theory, with the colour labelling an irreducible representation \cite{Witten1989}. On the knot complement, the classical saddles of the analytically continued theory are flat complex connections, satisfying $F_A=\dd A+A\wedge A=0$, with gauge-equivalence classes described by holonomy representations up to conjugation \cite{Witten2011}. Their actions and fluctuations supply the semiclassical saddle data; the Melvin--Morton--Rozansky (MMR) expansion describes perturbation theory along the abelian branch issuing from the trivial connection \cite{GGMnW2025}. These independently known structures provide a concrete test of analytic reconstruction from coefficient data.

A divergent formal series can admit analytic completions and encode nonperturbative content even though it defines no analytic germ. In the rational-gauge Analytic Umbral Framework (AUF) used here, one first continues the coefficient index to a complex variable and then pairs the resulting analytic \emph{coefficient clock} with a fixed rational Mellin--Barnes kernel. The inverse Mellin transform of the same clock determines a \emph{carrier function}, enabling analytic continuation. Analytic conditions that select the clock are part of this construction. The framework was developed in \cite{RicciAUF}, and applied to the completion of divergent perturbative series in \cite{AUFResurgence}, where Gevrey examples were compared with Borel--Laplace summation and a lognormal example was treated beyond every finite Gevrey order. 

The present paper investigates a substantially richer example in the latter class: the coloured Habiro interpolation series associated with the twist knot $5_2^-$.

Explicit cyclotomic formulas are available for twist knots
\cite{Habiro2002,Masbaum2003}, and the state integrals
associated with $5_2$ admit factorizations into $q$-series
\cite{GaroufalidisKashaev2017}.
The resurgence of Faddeev's quantum dilogarithm, which enters
these state integrals, is analysed in \cite{GK2021}.
The perturbative sectors and Stokes data of complex
Chern--Simons theory have been studied for this knot
\cite{GGM2023,GGMnW2025}.
Borel--Laplace summability of the nonabelian state-integral
perturbative series in the boundary-parabolic case has
been proved in \cite{FantiniWheeler2024}.
At fixed $0<q<1$, Kashaev, Mangazeev and Mari\~no
construct a rectified deformed Borel--Laplace completion
of the $5_2^-$ Habiro interpolation series \cite{KMM2026}.

We use AUF to reconstruct this divergent series and determine its exact analytic
carrier. The carrier is defined on a sector of the logarithmic covering;
its restriction to the positive ray gives the normalized
difference between the two lateral completions. For the
selected reconstruction, it represents the nonperturbative
aggregate before any decomposition into exponential
contributions. Our subsequent semiclassical analysis resolves
the asymptotic structure of this already determined object.

Habiro's cyclotomic expansion separates universal colour
factors from knot-dependent coefficients \cite{Habiro2002}.
For $q=\ee^{-h}\in(0,1)$, the series considered here is
\begin{dmath*}
\widehat J_{q,x}(z)=
\sum_{n=0}^\infty(q^{1+x},q^{1-x};q)_n m_n(h)z^n
\end{dmath*}.
When the colour parameter $x$ is a positive integer, it terminates and gives the
coloured Jones polynomial at $z=1$. At generic complex colour,
it is divergent. We first reconstruct the auxiliary series
$\widehat H_q(z)=\sum_{n\geq0}m_n(h)z^n$, then restore the
colour factors. The coefficients $m_n(h)$ satisfy
\begin{dmath}\label{intro:growth}
{m_n(h)=\ee^{h(2n^2+3n)}\bigl(1+O_q(q^n)\bigr)}
\end{dmath}
as $n\to\infty$ at fixed $q$. This growth exceeds
$A^n\Gamma(1+\alpha n)$ for every finite $\alpha\geq0$
and $A>0$, so no finite-order Borel--Le Roy transform produces
a convergent germ, although summation methods adapted to quadratic
exponential growth, including $q$-Borel--Laplace summation,
are available \cite{Zhang1999}.
Two limits must be distinguished: the divergent series in
$z$ is reconstructed at fixed $q$, whereas the resulting
analytic functions are then studied as $h\to0^+$.

The comparisons with Chern--Simons data concern explicitly normalized equations
and fluctuations; the construction does not assume an
identification with a prescribed physical integration cycle.

\medskip 
The article is organised as follows.

\noindent Sections~\ref{rec:sec-clock}--\ref{sec:colour} carry out the
exact construction. We first build an entire clock
with a positive moment representation for the auxiliary series. Positivity, integer samples and the exact recurrence still admit distinct clocks, as an explicit positive elliptic modification shows. A normalized right tail and one finite inverse moment select a unique density in the stated continuous class.
The clock's AUF rational pairing is a Stieltjes transform that satisfies
the exact auxiliary $q$-difference equation and admits a
logarithmic-Gaussian truncation bound. The colour transform
then gives an entire interpolation in $x$ and the exact
coloured carrier, which vanishes at terminating
colours.

Section~\ref{sec:semiclassical} establishes a uniform MMR
expansion with factorial remainder bounds at fixed scaled
colour $w_0=-hx$. The explicit joint $(w_0,z)$--domain includes
both lateral values at $z=1$ near $w_0=0$.
Analytic MMR asymptotics for integer-colour polynomials were
proved in \cite{GaroufalidisLe2011}; our estimates control the
selected complex-colour completion and its lateral boundary
values. Both determinations have the same perturbative
expansion, while their exponentially small difference is
already specified by the exact carrier.

Section~\ref{car:section} determines the carrier's
semiclassical structure at $z=1$. For real scaled colour,
extracting an exact theta factor reduces it to a one-dimensional
Gaussian integral with an exponentially controlled relative error. The real
saddle recovers the deformed flat-connection curve and Hessian.
At zero scaled colour, the action and first fluctuations agree
with the corresponding real-connection data, and an
all-orders identity relates the normalized fluctuation series
to that of a convergent $q$-series.

Finally, Section~\ref{cmp:section} compares the carrier with
that of the rectified deformed Borel--Laplace completion of
Kashaev, Mangazeev and Mari\~no \cite{KMM2026}, and proves that
the two analytic aggregates differ. Conclusions are drawn in Section~\ref{sec:discussion}.

\subsection{Notation and analytic pairing}\label{sec:notation}

We fix
\begin{dmath}\label{eq:global-q}
{q=\ee^{-h}\in(0,1),\qquad h>0,\qquad Q=(q;q)_\infty}
\end{dmath},
and use
\begin{dmath}\label{eq:pochhammer}
{(a;q)_n=\prod_{j=0}^{n-1}(1-aq^j),\qquad
(a;q)_\infty=\prod_{j=0}^\infty(1-aq^j),\qquad
{n\brack k}_q=\frac{(q;q)_n}{(q;q)_k(q;q)_{n-k}}}
\end{dmath}.
Products with several parameters mean products of the corresponding
shifted factorials. Powers of $q$ use its real logarithm. The basic
$q$-product identities are recorded in \cite[\S17]{NIST:DLMF}.

A hat denotes a formal series. On the logarithmic covering of
$\mathbb C^*$, a point is represented by $(r,\theta)$, with
$r>0$, $\theta\in\mathbb R$, and projection $z=r\ee^{\ii\theta}$.
The angle is not reduced modulo $2\pi$, and covering functions
carry a tilde. We use $\log z=\ln r+\ii\theta$ on the covering.
The symbols $\Log$ and $\Arg$ denote the principal planar
logarithm and argument, with $-\pi<\Arg z<\pi$.

The reference planar domain and argument are
\begin{dmath}\label{eq:planar-domain}
{\Omega=\mathbb C\setminus[0,\infty),\qquad
-2\pi<\arg_0 z<0,\qquad
\log_0 z=\ln|z|+\ii\arg_0 z}
\end{dmath}.
Thus $\Log(-z)=\log_0 z+\pi\ii$ on $\Omega$.
Untilded completions denote this reference determination:
$F(z)=\widetilde F(|z|,\arg_0 z)$.
The variable $x$ denotes colour, $w_0=-hx$ denotes scaled colour,
and $X=q^x=\ee^{w_0}$. The log-density variable is $y$.

For a formal series $\widehat F(z)=\sum_{n\geq0}c_nz^n$,
a coefficient clock $c(t)$ interpolates its coefficients, $c(n)=c_n$.
The rational AUF kernel is
\begin{dmath}\label{eq:rational-kernel}
{j_R(t;z)\defeq-\pi(-z)^t\csc(\pi t)
=(-z)^t\Gamma(-t)\Gamma(1+t)}
\end{dmath},
where $(-z)^t=\ee^{t\Log(-z)}$ on $\Omega$.
Its pairing with the clock is
\begin{dmath}\label{eq:generic-pairing}
{F(z)=\frac1{2\pi\ii}
\int_{\gamma-\ii\infty}^{\gamma+\ii\infty}
j_R(t;z)c(t)\,\dd t,\qquad -1<\gamma<0}
\end{dmath},
whenever the integral converges. Replacing $\Log(-z)$ by
$\ln r+\ii(\theta+\pi)$ gives its lift $\widetilde F(r, \theta)$.
Integer interpolation alone is insufficient: analytic domains,
growth and selecting data are part of the construction.
The Mellin--Barnes tools themselves are classical \cite{ParisKaminski2001}; AUF organizes them so that both the completion and its analytic variation are obtained from the same clock \cite{AUFResurgence}.

We use the clockwise deck difference
\begin{dmath}\label{eq:monodromy-convention}
{(\mathfrak M\widetilde F)(r,\theta)
=\widetilde F(r,\theta-2\pi)-\widetilde F(r,\theta)}
\end{dmath}.
Whenever the lateral values exist, we write
$F_\pm(s)=\lim_{\epsilon\downarrow0}F(s\ee^{\pm\ii\epsilon})$
and $\Disc F=F_+-F_-$ for $s>0$.
On the reference sheet these are the limits at
$\theta=-2\pi$ and $\theta=0$, respectively.

\section{A positive coefficient clock and its selection}
\label{rec:sec-clock}

With $h=-\ln q$, the Habiro interpolation series for
$5_2^-$ is
\begin{dmath*}
\widehat J_{q,x}(z)
=\sum_{n=0}^\infty(q^{1+x},q^{1-x};q)_n m_n(h)z^n
\end{dmath*}.
At a positive integer colour it terminates and gives the
coloured Jones polynomial at $z=1$; for generic complex
colour it is divergent. We first reconstruct the auxiliary
series formed by the knot coefficients,
\begin{dmath}\label{rec:formal-series}
\widehat H_q(z)={
\sum_{n=0}^\infty m_n(h)z^n,\qquad
m_n(h)=\ee^{h(2n^2+3n)}g_n(\ee^{-h}),\qquad
g_n(q)=\sum_{k=0}^n{n\brack k}_q q^{k(n+1)}
}
\end{dmath}
\cite[Eqs.~(5.54)--(5.55)]{KMM2026}.
In section~\ref{sec:colour} we then restore the colour factors
and construct the exact coloured carrier.

Since ${n\brack k}_q\leq(q;q)_k^{-1}$, the $q$-binomial
theorem gives
\begin{dmath}\label{rec:coefficient-growth}
{1\leq g_n(q)\leq\frac1{(q^{n+1};q)_\infty}
=1+O_q(q^n)}
\end{dmath}.
Thus $m_n(h)=\exp(2hn^2+3hn)(1+O_q(q^n))$ grows faster
than $A^n\Gamma(1+\alpha n)$ for every finite
$\alpha\geq0$ and $A>0$. The series is outside every
finite Gevrey class. We shall reconstruct it directly
from an entire interpolation of its coefficients.

\subsection{The clock, positive state and exact equations}

The construction starts from a Gaussian representation of the exact coefficient sum $g_n(q)$. The finite $q$-binomial theorem
\cite[Eq.~(17.2.35)]{NIST:DLMF} and the identity
$\mathbb E[\ee^{kU}]=q^{-k^2/2}$, where $U\sim N(0,h)$ is a Gaussian random variable  with mean zero and variance $h$, give
\begin{dmath}\label{rec:gaussian-coefficients}
g_n(q)={
\frac1{\sqrt{2\pi h}}
\int_{\mathbb R}\ee^{-v^2/(2h)}
(-\ee^v q^{n+3/2};q)_n\,\dd v,\qquad n\geq0
}
\end{dmath}.
Indeed, the $q$-product's $k$th term is
${n\brack k}_q q^{k^2/2+k(n+1)}\ee^{kv}$, and Gaussian
integration cancels $q^{k^2/2}$.

To continue in the order, we replace the finite $q$-product by
$(-\ee^v q^{t+3/2};q)_\infty/
(-\ee^v q^{2t+3/2};q)_\infty$ and transport the contour
to $\Gamma_t=\mathbb R+2ht$.
The possible poles lie at
$v=2ht+h(j+3/2)+(2\ell+1)\pi\ii$, with $j\geq0$ and
$\ell\in\mathbb Z$, so this contour avoids them for
every $t$. It agrees with the real line at integer
orders, and is deformable to it without crossing poles
when $|\IM t|<\pi/(2h)$. Including $q^{-t(2t+3)}$ and
putting $v=u+2ht$ yields the clock
\begin{dmath}\label{rec:clock}
c_q(t)\defeq\frac{q^{-3t}}{\sqrt{2\pi h}}
\int_{\mathbb R}\ee^{-u^2/(2h)-2tu}
\frac{(-\ee^u q^{3/2-t};q)_\infty}
{(-\ee^u q^{3/2};q)_\infty}\,\dd u
\end{dmath}.
Its defining $u$-contour and denominator are fixed and the
initial strip restriction is no longer needed.

\begin{proposition}\label{rec:prop-clock}
The function $c_q$ is entire, interpolates $c_q(n)=m_n(h)$
for $n\geq0$, and is the moment function of a positive
random variable $V_h$ with all real moments. In particular,
\begin{dmath}\label{rec:clock-values}
{c_q(0)=1,\qquad c_q(1)=q^{-5}(1+q^2)}
\end{dmath}.
\end{proposition}
\begin{proof}
For $\RE t$ in a compact interval, choose an integer
$M\geq\max(0,\RE t)$. Then
\begin{dmath*}
\left|\frac{(-\ee^u q^{3/2-t};q)_\infty}
{(-\ee^u q^{3/2};q)_\infty}\right|
\leq(-\ee^u q^{3/2-M};q)_M
\leq C_M\ee^{M\max(u,0)}
\end{dmath*}.
Gaussian domination proves entirety. At $t=n$, the
contour construction and \eqref{rec:gaussian-coefficients}
give $c_q(n)=q^{-n(2n+3)}g_n(q)$.

For the positive representation, take $U\sim N(0,h)$ and
define a nonnegative integer-valued variable $K$ by
\begin{dmath}\label{rec:conditional-k}
{\mathbb P(K=k\mid U=u)=
\frac{q^{k^2/2+k}\ee^{ku}}
{(q;q)_k(-\ee^u q^{3/2};q)_\infty},\qquad k\geq0}
\end{dmath}.
Euler's product expansion \cite[Eq.~(17.5.1)]{NIST:DLMF}
shows that these positive probabilities sum to one.
The resulting joint law is independent of $t$, and
\begin{dmath*}
\mathbb E[q^{-tK}\mid U=u]
=\frac{(-\ee^u q^{3/2-t};q)_\infty}
{(-\ee^u q^{3/2};q)_\infty}
\end{dmath*}.
Define
\begin{dmath}\label{rec:positive-variable}
{Y=h(K+3)-2U,\qquad V_h=\ee^Y}
\end{dmath}.
Averaging the conditional identity gives
\begin{dmath}\label{rec:moment-state}
c_q(t)={
q^{-3t}\mathbb E\!\left[
\ee^{-2tU}\mathbb E[q^{-tK}\mid U]\right]
=\mathbb E[V_h^t]
}
\end{dmath}.
For real $t$, Tonelli's theorem justifies the interchange
and the Gaussian bound proves finiteness. For complex
$t$, the same argument applies absolutely because
$|V_h^t|=V_h^{\RE t}$.
\end{proof}

The substitution $y=h(k+3)-2u$ in the joint density of
$(U,K)$ gives the strictly positive, normalized density
of $Y$:
\begin{dmath}\label{rec:density-original}
\rho_q(y)={
\frac1{2\sqrt{2\pi h}}
\sum_{k=0}^\infty
\frac{\ee^{-u_k(y)^2/(2h)}q^{k^2/2+k}\ee^{ku_k(y)}}
{(q;q)_k(-\ee^{u_k(y)}q^{3/2};q)_\infty},\qquad
u_k(y)\defeq\frac{h(k+3)-y}{2}
}
\end{dmath}.
Consequently, the clock is its bilateral Laplace transform:
\begin{dmath*}
c_q(t)={
\int_{\mathbb R}\ee^{ty}\rho_q(y)\,\dd y
=\int_0^\infty v^t\frac{\rho_q(\ln v)}v\,\dd v,
\qquad t\in\mathbb C
}
\end{dmath*}.
Both integrals converge absolutely by the real-moment bound.

\begin{proposition}\label{rec:prop-clock-recurrence}
For every $t\in\mathbb C$,
\begin{dmath}\label{rec:clock-recurrence}
q^{4t+9}c_q(t+2)
-\bigl(1-q^{t+2}+q^{2t+3}+q^{2t+4}\bigr)c_q(t+1)
-q^{-t-1}(1-q^{t+1})c_q(t)=0
\end{dmath}.
\end{proposition}

The telescoping proof is given in Appendix~\ref{app:fixed-q}.
At nonnegative integer orders, this is a recurrence for
$m_n(h)$. The bilateral Laplace transform also converts
it into the density equation
\begin{dmath}\label{rec:density-equation}
(\mathcal D_h\rho_q)(y)=0
\end{dmath},
where
\begin{dmath*}
(\mathcal D_h f)(y)\defeq
q\ee^{2y}f(y+4h)-q(1+q)\ee^y f(y+2h)
+q\ee^y f(y+h)+(1-\ee^y)f(y)
-q^{-1}f(y-h)
\end{dmath*}.
Fourier uniqueness gives the equation almost everywhere;
continuity makes it pointwise. It will be the equation
used to select the state by its boundary behaviour.

\subsection{Nonuniqueness and boundary selection}
\label{sel:section}

The integer coefficients and the clock recurrence do not select
a unique positive state. A periodic reweighting of the Gaussian
law makes this ambiguity explicit. Set
\begin{dmath}\label{sel:periodized-sech}
{\mathscr A_h(u)\defeq\sum_{m=-\infty}^\infty
\sech\!\left(\frac{u-mh}{2}\right),\qquad
P_h(u)\defeq
\frac{\mathscr A_h(u)}{\mathbb E[\mathscr A_h(U)]}}
\end{dmath}.
On the real axis, $P_h$ is positive, bounded and $h$-periodic,
with $\mathbb E[P_h(U)]=1$. It defines the positive clock
$c_{q,A}(t)\defeq\mathbb E[P_h(U)V_h^t]$.
For every integer $\ell$, completing the Gaussian square gives
\begin{dmath}\label{sel:tilted-insertion}
{\mathbb E[P_h(U)\ee^{\ell U}]
=\ee^{h\ell^2/2}\mathbb E[P_h(U+h\ell)]
=\ee^{h\ell^2/2}}
\end{dmath}.
These are the original Gaussian moments, so the finite-product
expansion at $t=n$ gives $c_{q,A}(n)=c_q(n)$ for every $n\geq0$.
Periodicity also preserves the telescoping identity behind
\eqref{rec:clock-recurrence}.

\begin{proposition}\label{sel:strict-counterexample}
The clock $c_{q,A}$ is distinct from $c_q$ and admits a
strictly positive log-density $\rho_{q,A}$ with all real
exponential moments. It satisfies
\eqref{rec:clock-recurrence}, has the same nonnegative
integer samples as $c_q$, and obeys the vertical bound
\eqref{rec:clock-vertical-bound}. Its log-density obeys
the quasiperiodicity \eqref{rec:density-quasi} and has
at most simple poles in the lattice
\eqref{rec:pole-lattice}.
\end{proposition}

The proof is in Appendix~\ref{app:selection}. Thus even these
complex analytic conditions leave an ambiguity in the choice of the clock.
The condition that distinguishes our density is its normalized
right tail. The $k=0$ term of \eqref{rec:density-original},
together with the estimates in Appendix~\ref{app:density}, gives
\begin{dmath}\label{rec:normalized-right-tail}
{G_h(y)\defeq\frac1{2\sqrt{2\pi h}}
\ee^{-(y-3h)^2/(8h)},\qquad
\frac{\rho_q(y)}{G_h(y)}
=1+O_q(\ee^{-y/4})}
\end{dmath}
as $y\to+\infty$. In contrast,
\begin{dmath*}
{\frac{\rho_{q,A}(y)}{G_h(y)}
=P_h\!\left(\frac{3h-y}{2}\right)+o(1)}
\end{dmath*}.
The nonconstant periodic multiplier prevents this ratio from
tending to one.

Uniqueness in the continuous class also requires control at
the left endpoint. We impose a finite inverse first moment,
$\int_{-\infty}^0\ee^{-y}\rho_q(y)\,\dd y<\infty$.
This concerns $V_h\to0$ and holds for our state because $K\geq0$:
\begin{dmath*}
{\mathbb E[V_h^{-1}]
=\mathbb E[q^{K+3}\ee^{2U}]
\leq q^3\mathbb E[\ee^{2U}]=q}
\end{dmath*}.
The following theorem applies these two endpoint conditions
to the difference of two candidate densities.

\begin{theorem}[Boundary selection]\label{sel:boundary-theorem}
Let $\eta:\mathbb R\to\mathbb C$ be continuous,
satisfy $\mathcal D_h\eta=0$, and obey
\begin{dmath}\label{sel:boundary-hypotheses}
{\frac{\eta(y)}{G_h(y)}\longrightarrow0
\quad(y\to+\infty),\qquad
\int_{-\infty}^0\ee^{-y}|\eta(y)|\,\dd y<\infty}
\end{dmath}.
Then $\eta=0$. The integral condition can be replaced
by $\eta(y)=o(\ee^y)$ as $y\to-\infty$.
\end{theorem}

Consequently, $\rho_q$ is the unique continuous positive
solution of \eqref{rec:density-equation} with
$\rho_q/G_h\to1$ and a finite inverse first moment.
The adjective \emph{canonical} refers to this specified
boundary class. The proof in Appendix~\ref{app:selection}
shows why the left condition is needed: any nonzero solution
left undetermined by the right tail behaves as $\ee^y$ times
a nonzero periodic factor at the other endpoint.

\section{Rational reconstruction and exact analytic variation}
\label{rec:sec-stieltjes}

The positive state gives the rational AUF completion
\begin{dmath}\label{rec:stieltjes}
{H_q(z)\defeq\mathbb E\left[\frac1{1-zV_h}\right]
=\int_{\mathbb R}\frac{\rho_q(y)}{1-z\ee^y}\,\dd y,
\qquad z\in\Omega}
\end{dmath}.
For $z\in\Omega$, this Stieltjes integral is equivalently
expressed as the Barnes pairing
\begin{dmath}\label{rec:mb-plane}
H_q(z)=\frac1{2\pi\ii}
\int_{\gamma-\ii\infty}^{\gamma+\ii\infty}
j_R(t;z)c_q(t)\,\dd t,\qquad {-1<\gamma<0}
\end{dmath},
where $j_R(t;z)=-\pi(-z)^t\csc(\pi t)$ and
$(-z)^t=\ee^{t\Log(-z)}$ uses the branch
$-\pi<\IM\Log(-z)<\pi$.
Indeed, inserting the classical Barnes integral of
$(1-z\ee^y)^{-1}$ into \eqref{rec:stieltjes} gives
\eqref{rec:mb-plane}: the finite moment $c_q(\gamma)$
and the exponential decay of
$\Gamma(-t)\Gamma(1+t)$ justify the interchange of
integrals. This is the rational pairing of the AUF
coefficient clock \cite{AUFResurgence}; no finite-order
Borel transform is needed for its construction.

The two representations agree on $\Omega$.
The Barnes integral also supplies the continuation
$\widetilde H_q(r,\theta)$, obtained by replacing
$\Log(-z)$ by $\ln r+\ii(\theta+\pi)$.
Its larger angular domain and exact variation are
established in Section~\ref{rec:sec-density}.

For $z<0$, one has $0<H_q(z)<1$. On the slit plane the function is holomorphic, and for every integer $N\geq1$ the finite geometric identity gives
\begin{dmath}\label{rec:exact-remainder}
H_q(z)-\sum_{n=0}^{N-1}m_n(h)z^n
=z^N\int_{\mathbb R}\frac{\ee^{Ny}\rho_q(y)}{1-z\ee^y}\,\dd y
\end{dmath}.
Fix $0<\delta\leq\pi$ and restrict $z$ to
$-2\pi+\delta\leq\arg_0z\leq-\delta$.
For $\vartheta=\arg_0z$ and $v\geq0$, the identity
\begin{dmath*}
|1-v\ee^{\ii\vartheta}|^2
=(1+v)^2\sin^2(\vartheta/2)
+(1-v)^2\cos^2(\vartheta/2)
\geq(1+v)^2\sin^2(\delta/2)
\end{dmath*}
bounds the denominator uniformly away from zero.
Taking $v=|z|\ee^y$ shows that the Stieltjes integrand
is bounded in absolute value by
$\rho_q(y)/\sin(\delta/2)$. This integrable bound,
available on every compact subset of $\Omega$, justifies
holomorphy by dominated integration.

Applying the same estimate to the exact remainder
\eqref{rec:exact-remainder}, and using
$\int_{\mathbb R}\ee^{Ny}\rho_q(y)\,\dd y=m_N(h)$,
gives
\begin{dmath}\label{rec:fixed-q-remainder}
\left|H_q(z)-\sum_{n=0}^{N-1}m_n(h)z^n\right|
\leq{
\frac{m_N(h)|z|^N}{\sin(\delta/2)}
\leq
\frac{\ee^{h(2N^2+3N)}|z|^N}{Q\sin(\delta/2)}
}
\end{dmath}.
The second inequality uses
$m_N(h)=\ee^{h(2N^2+3N)}g_N(\ee^{-h})$ and the bound
\begin{dmath*}
g_N(q)\leq{
\frac1{(q^{N+1};q)_\infty}
=\frac{(q;q)_N}{Q}
\leq\frac1Q
}
\end{dmath*},
which follows from \eqref{rec:coefficient-growth}
and $(q;q)_N\leq1$.

We can now choose the truncation order to minimize the
last bound. Put $\ell=\ln(1/|z|)$ and
$N_*=(\ell-3h)/(4h)$. Completing the square gives
\begin{dmath*}
h(2N^2+3N)-N\ell
=2h(N-N_*)^2-\frac{(\ell-3h)^2}{8h}
\end{dmath*}.
For $\ell>5h$, choose a positive integer $N$ nearest
to $N_*$. Then $|N-N_*|\leq1/2$, so the contribution
from integer rounding is at most $\ee^{h/2}$.
Consequently,
\begin{dmath}\label{rec:optimal-remainder}
\left|H_q(z)-\sum_{n=0}^{N-1}m_n(h)z^n\right|
\leq
\frac{\ee^{h/2}}{Q\sin(\delta/2)}
\ee^{-(\ell-3h)^2/(8h)}
\end{dmath}.
Here $N$ increases with $\ln(1/|z|)$ as $z\to0$ at
fixed $q$. This choice minimizes the final upper bound
in \eqref{rec:fixed-q-remainder} over integer truncation
orders. For this choice of truncation order, the remainder is
bounded above by a Gaussian in the logarithmic variable
$\ell=\ln(1/|z|)$.

\subsection{The exact generating-function equation}

The coefficient recurrence has an equivalent formulation
for the formal generating series $\widehat H_q$.
Define the linear $q$-difference operator
\begin{dmath*}
(\mathscr L_qF)(z)\defeq
F(q^5z)-q(1+q)zF(q^3z)+qzF(q^2z)
-z(1-qz)F(qz)-z^2F(z)
\end{dmath*}.
To obtain this operator from
\eqref{rec:clock-recurrence}, set $t=n\geq0$,
multiply by $q^{n+1}z^{n+2}$, and sum formally.
Reindexing the shifted coefficients gives
\begin{dmath*}
(\mathscr L_q\widehat H_q)(z)
={
c_q(0)+z\bigl[q^5c_q(1)-(1+q^2)c_q(0)\bigr]
=1
}
\end{dmath*},
where the last equality uses \eqref{rec:clock-values}.
The constant source term is therefore fixed by the initial
coefficients.

We now show that the positive analytic completion \eqref{rec:stieltjes} 
satisfies this equation exactly.

\begin{proposition}\label{rec:prop-h-equation}
The function $H_q$ defined by \eqref{rec:stieltjes}
satisfies
\begin{dmath}\label{rec:h-equation}
{(\mathscr L_qH_q)(z)=1,\qquad z\in\Omega}
\end{dmath}.
\end{proposition}

\begin{proof}
Multiply \eqref{rec:density-equation} by
$(1-qz\ee^y)^{-1}$ and integrate over the real line.
After translating the density in each term, the
resulting integral is taken against $\rho_q(y)\,\dd y$
with rational factor
\begin{dmath*}
\frac{q^9v^2}{1-q^5zv}
-\frac{q^3(1+q)v}{1-q^3zv}
+\frac{q^2v}{1-q^2zv}
+\frac{1-v}{1-qzv}
-\frac{q^{-1}}{1-zv},
\qquad v=\ee^y
\end{dmath*}.
Every term is integrable by the moment bounds and
the separation of $z$ from the positive real axis.
Polynomial division and multiplication by $qz^2$
give
\begin{dmath*}
(\mathscr L_qH_q)(z)-1
-z\bigl[q^5c_q(1)-q^2-1\bigr]=0
\end{dmath*}.
The bracket vanishes by \eqref{rec:clock-values},
which proves the assertion.
\end{proof}

Agreement of asymptotic coefficients alone would only
force the residual $(\mathscr L_qH_q)(z)-1$ to be smaller
than every power of $z$ on closed sectors at the origin.
The proposition establishes that this residual vanishes
identically. The reconstruction thus retains the exact
functional relation encoded by the coefficient sequence.

By linearity, differences between solutions of
\eqref{rec:h-equation} satisfy the corresponding
homogeneous equation. This constrains the analytic
ambiguity, while the boundary conditions of
Section~\ref{sel:section} provide the selection criterion.

\subsection{Density continuation and the bare carrier}
\label{rec:sec-density}

The selected density also determines the analytic variation of
the completion. We first continue the density in its complex
variable $y$ and use the vertical decay of its transform to lift
the Barnes pairing to the logarithmic covering. The resulting
carrier will describe the variation between adjacent sheets.

\begin{proposition}\label{rec:prop-density-meromorphic}
The density extends meromorphically to $\mathbb C$, with genuine
simple poles precisely at
\begin{dmath}\label{rec:pole-lattice}
{\Lambda_h=\{nh+(4j+2)\pi\ii:n,j\in\mathbb Z\}}
\end{dmath}.
It satisfies
\begin{dmath}\label{rec:density-quasi}
{\rho_q(y+8\pi\ii m)
=\exp\!\left(\frac{8\pi^2m^2}{h}-\frac{2\pi\ii m y}{h}\right)
\rho_q(y),\qquad m\in\mathbb Z}
\end{dmath}.
On every closed substrip of $|\IM y|<2\pi$, its tails obey
\begin{dmath}\label{rec:horizontal-density-bounds}
|\rho_q(\xi+\ii v)|\leq C_{q,\epsilon}
\begin{cases}
\ee^{-\xi^2/(8h)+3\xi/4},&\xi\geq0,\\
\ee^{-\xi^2/(4h)+\xi},&\xi\leq0,
\end{cases}
\qquad |v|\leq2\pi-\epsilon
\end{dmath}.
Moreover, for every compact real interval $I$,
\begin{dmath}\label{rec:clock-vertical-bound}
\sup_{\sigma\in I}|c_q(\sigma+\ii\tau)|
\leq C_{I,q}\ee^{-2\pi|\tau|}
\end{dmath},
and the exponent $2\pi$ is optimal on each fixed vertical line.
\end{proposition}

The density formulas, residues and contour estimates are proved
in Appendix~\ref{app:density}. We retain the notation $\rho_q$
for the single-valued meromorphic continuation in $y$ of the density.

With the covering convention of Section~\ref{sec:notation},
the lifted Barnes pairing is
\begin{dmath}\label{rec:lifted-barnes}
\widetilde H_q(r,\theta)=\frac1{2\pi\ii}
\int_{\gamma-\ii\infty}^{\gamma+\ii\infty}
-\pi\csc(\pi t)c_q(t)\,r^t
\ee^{\ii t(\theta+\pi)}\,\dd t,
\qquad {-1<\gamma<0}
\end{dmath}.
The cosecant supplies an additional factor
$O(\ee^{-\pi|\IM t|})$, so the integral converges absolutely
and locally uniformly for $|\theta+\pi|<3\pi$.
It agrees with the planar completion on the reference sheet:
\begin{dmath*}
{H_q(z)=\widetilde H_q(|z|,\arg_0z),\qquad z\in\Omega}
\end{dmath*}.

We call $(2\pi\ii)^{-1}\mathfrak M\widetilde H_q$ the
\emph{carrier}. Its restriction to the positive ray gives the
normalized upper-minus-lower discontinuity, since
\begin{dmath*}
{\mathfrak M\widetilde H_q(s,0)
=\widetilde H_q(s,-2\pi)-\widetilde H_q(s,0)
=H_{q,+}(s)-H_{q,-}(s),\qquad s>0}
\end{dmath*}.
Each integer power of $z$ is invariant under a full turn.
The carrier therefore describes analytic information that
termwise continuation of the formal series cannot reveal.

\begin{theorem}[Exact carrier]\label{rec:thm-carrier}
The lift $\widetilde H_q$ extends meromorphically to the
logarithmic covering of $\mathbb C^*$, and
\begin{dmath}\label{rec:carrier}
{(\mathfrak M\widetilde H_q)(r,\theta)
=2\pi\ii\rho_q(-\ln r-\ii\theta)}
\end{dmath}.
The lift is holomorphic for $-4\pi<\theta<2\pi$ and has genuine
simple poles at
\begin{dmath*}
{(r,\theta)=(q^n,-4\pi),\qquad
(r,\theta)=(q^n,2\pi),\qquad n\in\mathbb Z}
\end{dmath*}.
These are the nearest pole rows on either side of the reference
ray $\theta=-\pi$. Moreover, $\mathfrak M^k\widetilde H_q$
is not identically zero for any integer $k\geq1$.
\end{theorem}

\begin{proof}
The Barnes integrals at $\theta$ and $\theta-2\pi$ both
converge when $|\theta|<2\pi$. On this overlap, the identity
\begin{dmath*}
-\pi\csc(\pi t)\ee^{\ii t(\theta+\pi)}
(\ee^{-2\pi\ii t}-1)
=2\pi\ii\ee^{\ii t\theta}
\end{dmath*}
gives
\begin{dmath*}
\frac{(\mathfrak M\widetilde H_q)(r,\theta)}{2\pi\ii}
=\frac1{2\pi\ii}
\int_{\gamma-\ii\infty}^{\gamma+\ii\infty}
c_q(t)r^t\ee^{\ii t\theta}\,\dd t
\end{dmath*}.
This cancellation explains the term \emph{bare}: the carrier
is obtained by removing the cosecant factor from the pairing.

Fourier inversion of $\ee^{\gamma y}\rho_q(y)$ gives
\begin{dmath*}
\rho_q(y)=\frac1{2\pi\ii}
\int_{\gamma-\ii\infty}^{\gamma+\ii\infty}
\ee^{-ty}c_q(t)\,\dd t
\end{dmath*}
for real $y$. By \eqref{rec:clock-vertical-bound}, the integral
is holomorphic for $|\IM y|<2\pi$, so the equality extends
throughout that strip. Setting $y=-\ln r-\ii\theta$ proves
\eqref{rec:carrier} on the overlap.

The two forms
\begin{dmath*}
\begin{gathered}[b]
\widetilde H_q(r,\theta)
=\widetilde H_q(r,\theta-2\pi)
-2\pi\ii\rho_q(-\ln r-\ii\theta),\\
\widetilde H_q(r,\theta)
=\widetilde H_q(r,\theta+2\pi)
+2\pi\ii\rho_q(-\ln r-\ii(\theta+2\pi))
\end{gathered}
\end{dmath*}
continue the lift to increasing and decreasing angles.
Since $\rho_q$ is meromorphic on $\mathbb C$, iteration gives
meromorphic continuation to the whole covering, with agreement
on successive overlaps.
At $(q^n,2\pi)$ the first shifted term is regular and the
density has a genuine pole at $nh-2\pi\ii$.
At $(q^n,-4\pi)$ the second formula similarly uses the density
pole at $nh+2\pi\ii$. Neither pole can cancel, and the initial
holomorphy sector excludes any nearer pole row.

Repeated differences give
\begin{dmath}\label{rec:iterated-carrier}
{(\mathfrak M^k\widetilde H_q)(r,\theta)
=2\pi\ii\Delta_{2\pi\ii}^{\,k-1}
\rho_q(-\ln r-\ii\theta),\qquad k\geq1}
\end{dmath},
where $\Delta_a f(y)=f(y+a)-f(y)$.
For $k=1$, this is nonzero by positivity of the real density.
If it vanished for some $k\geq2$, then, for any real
$\xi\notin h\mathbb Z$, the pole-free sequence
$\rho_q(\xi+2\pi\ii m)$ would be polynomial in $m$ of degree
at most $k-2$. But \eqref{rec:density-quasi} gives
\begin{dmath*}
|\rho_q(\xi+8\pi\ii m)|
=\rho_q(\xi)\ee^{8\pi^2m^2/h}
\end{dmath*},
which contradicts polynomial growth.
\end{proof}

The horizontal density bound gives, uniformly on closed angular
subsectors of $|\theta|<2\pi$,
\begin{dmath}\label{rec:flat-carrier-bound}
(\mathfrak M\widetilde H_q)(r,\theta)
=O_{q,\epsilon}\!\left(
\ee^{-(\ln r)^2/(8h)-3\ln r/4}\right),
\qquad {r\downarrow0,\quad|\theta|\leq2\pi-\epsilon}
\end{dmath}.
Thus the carrier is flat to every algebraic order in $r$.
On the positive ray its precise leading behaviour is
\begin{dmath}\label{rec:small-z-carrier}
{\frac{H_{q,+}(s)-H_{q,-}(s)}{2\pi\ii}
=\rho_q(\ell)\sim\frac1{2\sqrt{2\pi h}}
\ee^{-(\ell-3h)^2/(8h)},\qquad
\ell=\ln(1/s),\quad s\downarrow0}
\end{dmath}.
This has the same logarithmic-Gaussian scale as the optimized
remainder bound \eqref{rec:optimal-remainder}.
The next section applies the colour transformation to both
the completion and its exact analytic carrier.

\section{Colour interpolation and the exact carrier}
\label{sec:colour}

The preceding sections reconstructed the auxiliary series
from the selected positive state, whose moments are
$m_m(h)=\mathbb E[V_h^m]$.
Restoring colour amounts to multiplying each coefficient
by its universal colour factor. We implement this operation
by changing the kernel paired with $V_h$, while retaining
the state already selected. With $X=q^x$ and
$a_m(q,x)\defeq(qX,q/X;q)_m$, the formal target is
\begin{dmath}\label{col:formal-J}
\widehat J_{q,x}(z)=
\sum_{m=0}^\infty a_m(q,x)m_m(h)z^m
\end{dmath}.
At a positive integer colour $x=n$, the series terminates and
its value at $z=1$ is the coloured Jones polynomial in our
normalization \cite{Habiro2002,KMM2026}. For complex colour,
we construct the analytic completion and its carrier from
the same state. Throughout this section, $q\in(0,1)$ is fixed.

\subsection{Kernel continuation and the AUF pairing}

The rational kernel $(1-\zeta)^{-1}$ has all Taylor
coefficients equal to one. To multiply the moments
$m_m(h)$ by $a_m(q,x)$, we replace it by the colour kernel
\begin{dmath*}
\phi_X(q,\zeta)\defeq
\sum_{m=0}^\infty(qX,q/X;q)_m\zeta^m,
\qquad |\zeta|<1
\end{dmath*}.
The finite products are bounded uniformly in $m$ on compact
colour sets, so this series converges normally there.
The formal coefficient calculation suggests the pairing
$\mathbb E[\phi_{q^x}(q,zV_h)]$.
To define it analytically, we must first continue the
kernel beyond its disc of convergence, since $V_h$ has
unbounded support. We obtain this continuation by
rewriting a sufficiently far tail as a convergent sum
of rational kernels.

The finite product $a_m(q,x)=(qX,q/X;q)_m$ contains
the factors $(1-q^jX)(1-q^j/X)$ with $1\leq j\leq m$.
For $m+1>|\RE x|$, it can therefore be written as
\begin{dmath*}
a_m(q,x)=
\frac{(qX,q/X;q)_\infty}
{(q^{m+1}X,q^{m+1}/X;q)_\infty}
\end{dmath*}.
The denominator contains precisely the factors with
$j\geq m+1$, which cancel the corresponding factors
in the numerator. The latter is independent of $m$.
We denote it by $A_q(x)$ and expand the
reciprocal product $[(uX,u/X;q)_\infty]^{-1}$ in powers
of $u$, with coefficients $b_k(q,x)$, before setting
$u=q^{m+1}$:
\begin{dmath}\label{col:A-b}
{A_q(x)\defeq(qX,q/X;q)_\infty,\qquad
b_k(q,x)\defeq\sum_{\ell=0}^k
\frac{X^{2\ell-k}}{(q;q)_\ell(q;q)_{k-\ell}}}
\end{dmath}.
The $q$-binomial theorem and $(q;q)_j\geq Q =(q;q)_\infty>0$ give
\begin{dmath}\label{col:b-generating}
\begin{gathered}[b]
\sum_{k=0}^\infty b_k(q,x)u^k
=\frac1{(uX,u/X;q)_\infty},
\qquad |u|<q^{|\RE x|},\\
|b_k(q,x)|\leq(k+1)Q^{-2}q^{-\alpha k},
\qquad |\RE x|\leq\alpha
\end{gathered}
\end{dmath}.
For an integer $N\geq0$ with $N+1>|\RE x|$, splitting
the infinite products at $m\geq N$ gives
$a_m=A_q\sum_{k\geq0}q^{(m+1)k}b_k$.
Summing the resulting geometric series yields
\begin{dmath}\label{col:phi-subtraction}
\phi_X(q,\zeta)
=\sum_{m=0}^{N-1}a_m(q,x)\zeta^m
+A_q(x)\zeta^N\sum_{k=0}^\infty
\frac{q^{(N+1)k}b_k(q,x)}{1-q^k\zeta}
\end{dmath}.
The finite sum is empty for $N=0$. The last series converges
normally on compact sets with $|\RE x|<N+1$, away from
the possible simple poles $\zeta=q^{-k}$.
Different choices of $N$ continue the same germ, and hence
define one kernel for all complex colours.

For $K\Subset\Omega$, set
\begin{dmath}\label{col:rational-bound}
{C_K\defeq
\sup_{z\in K,\,v\geq0}|1-zv|^{-1}<\infty}
\end{dmath}.
If $E$ is a compact colour set and
$N+1>\sup_{x\in E}|\RE x|$, equations
\eqref{col:b-generating}--\eqref{col:phi-subtraction} imply
\begin{dmath*}
\sup_{x\in E,\,z\in K}|\phi_{q^x}(q,zv)|
\leq C_{E,K,N}(1+v^N),\qquad v\geq0
\end{dmath*}.
The finite moment $m_N(h)$ therefore permits the pairing
\begin{dmath}\label{col:expectation}
J_{q,x}(z)\defeq{
\mathbb E[\phi_{q^x}(q,zV_h)]
=\int_{\mathbb R}\phi_{q^x}(q,z\ee^y)\rho_q(y)\,\dd y,
\qquad x\in\mathbb C,\quad z\in\Omega}
\end{dmath}.
The state is unchanged; the continued colour kernel replaces
the rational kernel of the auxiliary completion.

\begin{theorem}[Entire colour interpolation]\label{col:entire-colour}
The function \eqref{col:expectation} is jointly holomorphic
on $\mathbb C\times\Omega$, even in $x$, and periodic in
$x$ with period $2\pi\ii/h$. For every integer $n\geq1$,
\begin{dmath}\label{col:integer-J}
J_{q,\pm n}(z)=\sum_{m=0}^{n-1}
(q^{1+n},q^{1-n};q)_m m_m(h)z^m
\end{dmath}.
At $z=1$, this is the coloured Jones polynomial in the
normalization of \eqref{col:formal-J}.
\end{theorem}
\begin{proof}
The majorant above is integrable and uniform on compact
parameter sets, proving holomorphy. Symmetry and periodicity
follow from dependence on $X$ through the pair $(X,X^{-1})$.
At $x=\pm n$ the kernel is a polynomial of degree $n-1$,
and taking its expectation gives \eqref{col:integer-J}.
The same specialization holds at
$x=\pm n+2\pi\ii k/h$. There is no termination at $x=0$.
\end{proof}

For later estimates, define the weighted rational pairings
\begin{dmath}\label{col:B-N}
B_{N,q}(z)\defeq{
\mathbb E\left[\frac{V_h^N}{1-zV_h}\right]
=\int_{\mathbb R}
\frac{\ee^{Ny}\rho_q(y)}{1-z\ee^y}\,\dd y,
\qquad N\geq0}
\end{dmath}.
Here $B_{0,q}=H_q$ and
$|B_{N,q}(q^kz)|\leq C_Km_N(h)$ for $z\in K$.
Integrating \eqref{col:phi-subtraction} gives the exact subtraction
\begin{dmath}\label{col:continued-J}
J_{q,x}(z)=\sum_{m=0}^{N-1}a_m(q,x)m_m(h)z^m
+A_q(x)z^N\sum_{k=0}^\infty
q^{(N+1)k}b_k(q,x)B_{N,q}(q^kz)
\end{dmath},
normally convergent for $|\RE x|<N+1$ and $z\in\Omega$.
For fixed $q,x,N$, its remainder is $O(|z|^N)$ on closed
angular sectors separated from the positive ray, by the
resolvent bound used in \eqref{rec:fixed-q-remainder}.
Arbitrarily large $N$ therefore reconstruct the formal
series \eqref{col:formal-J}.

For $N=0$, this becomes
\begin{dmath}\label{col:initial-J}
{J_{q,x}(z)=A_q(x)\sum_{k=0}^\infty
q^kb_k(q,x)H_q(q^kz),\qquad |\RE x|<1}
\end{dmath},
the same universal colour transform as in
\cite[Proposition~2]{KMM2026}, here derived for the selected
auxiliary completion. The subtracted formula
\eqref{col:continued-J} extends it to every complex colour.

\subsection{The modified density and the analytic carrier}

The preceding construction defines the coloured completion
by pairing the colour kernel with the selected state.
To determine its analytic variation, we now rewrite this
pairing in terms of a modified density.

For $|\RE x|<1$, the colour transform
\eqref{col:initial-J} is a sum of dilated auxiliary
completions. Since $q^k=\ee^{-kh}$, the substitution
$u=y+kh$ gives
\begin{dmath*}
H_q(q^kz)={
\int_{\mathbb R}
\frac{\rho_q(u)}{1-z\ee^{u-kh}}\,\dd u
=
\int_{\mathbb R}
\frac{\rho_q(y+kh)}{1-z\ee^y}\,\dd y
}
\end{dmath*}.
All terms now have the same rational kernel.
Their translated densities therefore combine into
\begin{dmath}\label{col:modified-density}
\rho_{q,x}(y)\defeq
A_q(x)\sum_{k=0}^\infty
q^kb_k(q,x)\rho_q(y+kh)
\end{dmath}.
The horizontal bounds \eqref{rec:horizontal-density-bounds}
give Gaussian decay in $k$ on compact subsets of
$|\IM y|<2\pi$. Together with \eqref{col:b-generating},
they prove normal convergence locally in $(x,y)$.
Thus $\rho_{q,x}$ is entire in $x$ and holomorphic in this
$y$-strip. We use the same symbol for the modified density
on the real axis and its holomorphic continuation.

Normal convergence controls the modified density on
compact sets. To justify integration over the whole real
axis, we also need weighted integrability.
For real $\beta$, the substitution $u=y+kh$ gives
\begin{dmath*}
\int_{\mathbb R}\ee^{\beta y}\rho_q(y+kh)\,\dd y
={
q^{\beta k}\int_{\mathbb R}\ee^{\beta u}\rho_q(u)\,\dd u
=
q^{\beta k}c_q(\beta)
}
\end{dmath*}.
Applying the triangle inequality to
\eqref{col:modified-density}, we obtain, whenever
$\beta+1>|\RE x|$,
\begin{dmath}\label{col:modified-moment-bound}
\int_{\mathbb R}\ee^{\beta y}|\rho_{q,x}(y)|\,\dd y
\leq |A_q(x)|c_q(\beta)
\sum_{k=0}^\infty q^{(\beta+1)k}|b_k(q,x)|
<\infty
\end{dmath}.
The condition on $\beta$ makes the last series converge
by \eqref{col:b-generating}: its terms are bounded by
a constant times
$(k+1)q^{(\beta+1-|\RE x|)k}$.
In the Mellin representation, translations of the
logarithmic density become multiplicative factors.
The resulting colour multiplier is
\begin{dmath}\label{sc:colour-multiplier}
\mathfrak a_q(t,x)\defeq
\frac{(q^{1+x},q^{1-x};q)_\infty}
{(q^{1+t+x},q^{1+t-x};q)_\infty}
\end{dmath},
with
\begin{dmath}\label{col:modified-transform}
\int_{\mathbb R}\ee^{ty}\rho_{q,x}(y)\,\dd y
={
A_q(x)c_q(t)\sum_{k=0}^\infty q^{(1+t)k}b_k(q,x)
=c_q(t)\mathfrak a_q(t,x),
\qquad \RE t+1>|\RE x|}
\end{dmath}.
The preceding weighted bound, applied with $\beta=\RE t$,
justifies integrating the series in
\eqref{col:modified-density} term by term.
The resulting sum is evaluated using
\eqref{col:b-generating} with $u=q^{1+t}$.

For colours with $A_q(x)\ne0$, the product
$c_q(t)\mathfrak a_q(t,x)$ is a meromorphic coefficient clock:
at every integer $m\geq0$, it takes the value
$a_m(q,x)m_m(h)$.
At terminating colours its restriction to the half-plane
$\RE t+1>|\RE x|$ vanishes; the surviving finite coefficients
are retained by the subtraction polynomial in
\eqref{col:subtracted-barnes}.

In the initial strip $|\RE x|<1$, the modified density
therefore gives a rational integral representation of
$J_{q,x}$, namely:
\begin{dmath}\label{col:initial-cauchy}
J_{q,x}(z)={
\int_{\mathbb R}\frac{\rho_{q,x}(y)}{1-z\ee^y}\,\dd y
=\int_0^\infty
\frac{\rho_{q,x}(-\ln\xi)}{\xi-z}\,\dd\xi,
\qquad |\RE x|<1}
\end{dmath}.
For arbitrary colour, choose an integer $N\geq0$ with
$N+1>|\RE x|$ and write
$P_{N,q,x}(z)=
\sum_{m=0}^{N-1}a_m(q,x)m_m(h)z^m$.
The substitution $u=y+kh$ in \eqref{col:B-N} gives
\begin{dmath*}
q^{(N+1)k}B_{N,q}(q^kz)
=
q^k\int_{\mathbb R}
\frac{\ee^{Ny}\rho_q(y+kh)}{1-z\ee^y}\,\dd y
\end{dmath*}.
Summing the tail in \eqref{col:continued-J} therefore
reconstructs the same modified density:
\begin{dmath*}
J_{q,x}(z)-P_{N,q,x}(z)
={
z^N\int_{\mathbb R}
\frac{\ee^{Ny}\rho_{q,x}(y)}{1-z\ee^y}\,\dd y
=
z^N\int_0^\infty
\frac{\rho_{q,x}(-\ln\xi)}{\xi^N(\xi-z)}\,\dd\xi,
\qquad N+1>|\RE x|}
\end{dmath*}.
Absolute convergence follows from
\eqref{col:modified-moment-bound} with $\beta=N$.
The density is independent of the subtraction order.

Its transform also gives the equivalent Barnes representation
\begin{dmath}\label{col:subtracted-barnes}
J_{q,x}(z)=P_{N,q,x}(z)
+\frac1{2\pi\ii}
\int_{\gamma-\ii\infty}^{\gamma+\ii\infty}
j_R(t;z)c_q(t)\mathfrak a_q(t,x)\,\dd t
\end{dmath},
where $N-1<\gamma<N$ and $\gamma+1>|\RE x|$.
To derive this representation, use the logarithmic form
of the remainder above and insert
\begin{dmath*}
\frac1{1-z\ee^y}
={
\frac1{2\pi\ii}
\int_{\sigma-\ii\infty}^{\sigma+\ii\infty}
j_R(s;z)\ee^{sy}\,\dd s,
\qquad -1<\sigma<0
}
\end{dmath*}.
The inner density transform is evaluated at $N+s$:
by \eqref{col:modified-transform}, it equals
$c_q(N+s)\mathfrak a_q(N+s,x)$.
Putting $t=N+s$ gives $N-1<\gamma<N$.
The exterior factor $z^N$ is absorbed by the identity
$z^Nj_R(t-N;z)=j_R(t;z)$.
The condition $\gamma+1>|\RE x|$ supplies the absolute
weighted moment needed to interchange the integrals;
the rational Barnes kernel supplies vertical decay
for $z\in\Omega$.
An admissible line exists precisely when
$N+1>|\RE x|$.

Replacing $\Log(-z)$ by $\ln r+\ii(\theta+\pi)$ in
\eqref{col:subtracted-barnes} defines the lifted completion.
Up to a factor independent of $\tau$, the
integrand is bounded by $\ee^{-3\pi|\tau|-\tau(\theta+\pi)}$.
Both ends of the vertical integral converge for
$|\theta+\pi|<3\pi$, giving the sector
$-4\pi<\theta<2\pi$.
The continuations obtained from different admissible
subtractions agree, since they agree with $J_{q,x}$
on the reference planar sheet.

\begin{proposition}[Exact coloured carrier]
\label{car:mellin-theorem}
For $r>0$, $|\theta|<2\pi$ and $\gamma+1>|\RE x|$, the exact coloured carrier is
\begin{dmath}\label{car:mellin}
\widetilde{\mathcal C}_{q,x}(r,\theta)
\defeq{
\frac1{2\pi\ii}
\int_{\gamma-\ii\infty}^{\gamma+\ii\infty}
c_q(t)\mathfrak a_q(t,x)r^t\ee^{\ii t\theta}\,\dd t
=\rho_{q,x}(-\ln r-\ii\theta)}
\end{dmath}.
The integral converges absolutely and locally uniformly
on its admissible parameter sets. The carrier is entire
in $x$, holomorphic on this covering sector, and satisfies
\begin{dmath}\label{col:covering-carrier}
(\mathfrak M\widetilde J_{q,x})(r,\theta)
=2\pi\ii\widetilde{\mathcal C}_{q,x}(r,\theta)
\end{dmath}.
\end{proposition}
\begin{proof}
On an admissible line $t=\gamma+\ii\tau$,
\eqref{col:b-generating} bounds $\mathfrak a_q(t,x)$
uniformly in $\tau$. Hence
\eqref{rec:clock-vertical-bound} gives
\begin{dmath*}
|c_q(\gamma+\ii\tau)
\mathfrak a_q(\gamma+\ii\tau,x)|
\leq C\ee^{-2\pi|\tau|}
\end{dmath*}.
The angular factor in the bare Mellin integral has
modulus $\ee^{-\tau\theta}$, so both ends converge
for $|\theta|<2\pi$, locally uniformly in the
admissible parameters.

By \eqref{col:modified-moment-bound}, the function
$\ee^{\gamma y}\rho_{q,x}(y)$ is integrable.
Its Fourier transform is
$c_q(\gamma+\ii\tau)\mathfrak a_q(\gamma+\ii\tau,x)$,
which is also integrable by the preceding bound.
Fourier inversion therefore gives
\begin{dmath*}
\rho_{q,x}(y)=\frac1{2\pi\ii}
\int_{\gamma-\ii\infty}^{\gamma+\ii\infty}
\ee^{-ty}c_q(t)\mathfrak a_q(t,x)\,\dd t
\end{dmath*}
for real $y$. The same exponential bound makes this
integral holomorphic for $|\IM y|<2\pi$, so the identity
extends throughout that strip.
Taking $y=-\ln r-\ii\theta$ proves \eqref{car:mellin}.
The density identity also proves independence of the
admissible vertical line and entire dependence on $x$.

To compute the clockwise variation, choose an admissible
noninteger Barnes line and its corresponding subtraction
order. The integrals at $\theta$ and $\theta-2\pi$
converge simultaneously for $|\theta|<2\pi$.
Every integer power in $P_{N,q,x}$ is unchanged by a
full turn, so the polynomial cancels.
The integral acquires the factor
$\ee^{-2\pi\ii t}-1
=-2\ii\ee^{-\pi\ii t}\sin(\pi t)$, which cancels
the cosecant.
The remaining integral is $2\pi\ii$ times the bare
Mellin integral in \eqref{car:mellin}, proving
\eqref{col:covering-carrier}.
\end{proof}

The positive-ray boundary values can also be read from
the Cauchy representation. At $z=s\pm\ii0$, its
denominator is $\xi-s\mp\ii0$.
The Plemelj formula therefore gives
$\pm\pi\ii$ times the Cauchy weight evaluated at
$\xi=s$, in addition to the principal-value integral.
For the auxiliary function,
\begin{dmath}\label{col:H-laterals}
{H_{q,\pm}(s)=\PV\int_{\mathbb R}
\frac{\rho_q(y)}{1-s\ee^y}\,\dd y
\;\pm\pi\ii\rho_q(-\ln s),\qquad s>0}
\end{dmath}.
For the full completion, 
\begin{dmath}\label{col:J-laterals}
J_{q,x,\pm}(s)
={
P_{N,q,x}(s)
+s^N\PV\int_0^\infty
\frac{\rho_{q,x}(-\ln\xi)}{\xi^N(\xi-s)}\,\dd\xi
\;\pm\pi\ii\rho_{q,x}(-\ln s)}
\end{dmath}.
The weighted density $\ee^{Ny}\rho_q(y)$ and its first
derivative are bounded by Fourier inversion and
\eqref{rec:clock-vertical-bound}. Their translated series
give the same regularity for $\ee^{Ny}\rho_{q,x}(y)$.
Together with \eqref{col:modified-moment-bound}, this
justifies the principal values and lateral limits locally
uniformly in $x$ and $s>0$. Both lateral values are entire
in colour.
Their difference is the restriction of the analytic carrier:
\begin{dmath}\label{col:J-jump}
J_{q,x,+}(s)-J_{q,x,-}(s)
={
2\pi\ii\widetilde{\mathcal C}_{q,x}(s,0)
=2\pi\ii\rho_{q,x}(-\ln s)
=2\pi\ii A_q(x)\sum_{k=0}^\infty
q^kb_k(q,x)\rho_q(kh-\ln s)}
\end{dmath}.
This sign agrees with
$J_{q,x,+}(s)=\widetilde J_{q,x}(s,-2\pi)$ and
$J_{q,x,-}(s)=\widetilde J_{q,x}(s,0)$.
At a terminating colour $x=\pm n$, $n\geq1$,
we may choose $N\geq n$.
Since $A_q(x)=0$, the normally convergent series
\eqref{col:modified-density} gives $\rho_{q,x}=0$.
The integral remainder and the carrier therefore vanish,
while $P_{N,q,x}$ retains exactly the surviving terms
of the polynomial \eqref{col:integer-J}.

The selected clock thus determines the analytic aggregate
before any decomposition into exponential contributions.
Section~\ref{sec:semiclassical} establishes the perturbative
$h$-expansion of the completion, and
Section~\ref{car:section} resolves the semiclassical
structure of its carrier. The bounds above concern fixed
$q$; the estimates uniform in $h$ and the subtraction order
are proved in Appendix~\ref{app:semiclassical}.

\section{Uniform semiclassical reconstruction}
\label{sec:semiclassical}

Section~\ref{sec:colour} constructed the completion and its
carrier exactly. We now establish the expansion of
$J_{\ee^{-h},-w_0/h}(z)$ as $h\to0^+$ with scaled colour
$w_0=-hx$ fixed.
Expanding the individual Habiro coefficients identifies the
candidate terms. To justify their expansion for the completed
function, we must also control indices of order $h^{-1}$ and
the remainder of the exact pairing.
We first obtain the necessary moment estimates, including a
simpler result for the auxiliary completion, and then apply
the subtracted coloured pairing.

\subsection{Moment estimates and the auxiliary expansion}

The prescribed moments are
\begin{dmath*}
m_n(h)={
q^{-n(2n+3)}\sum_{k=0}^n{n\brack k}_q q^{k(n+1)},
\qquad q=\ee^{-h}}
\end{dmath*}.
The Gaussian binomial coefficient counts binary words with
$k$ ones, weighted by their inversions. An inversion is a
pair of positions $i<j$ containing a one followed by a zero:
\begin{dmath*}
{n\brack k}_q={
\sum_{\substack{\varepsilon\in\{0,1\}^n\\
\sum_{j=1}^n\varepsilon_j=k}}
q^{I(\varepsilon)},\qquad
I(\varepsilon)=\sum_{1\leq i<j\leq n}
\varepsilon_i(1-\varepsilon_j)}
\end{dmath*}.
For example, the words $100,010,001$ give
${3\brack1}_q=q^2+q+1$.
Giving each word probability $2^{-n}$ is equivalent to taking
independent fair Bernoulli variables $\varepsilon_i$.
The finite moment sum then becomes
\begin{dmath}\label{sc:bernoulli}
m_n(h)={
2^n\mathbb E_\varepsilon[\ee^{hS_n}],\qquad
S_n=2n^2+3n
-(n+1)\sum_{i=1}^n\varepsilon_i
-\sum_{1\leq i<j\leq n}\varepsilon_i(1-\varepsilon_j)}
\end{dmath}.
Here $\mathbb E_\varepsilon$ averages over binary words.
This representation supplies Taylor coefficients at fixed $n$
and quantitative bounds when $n$ grows.

\begin{proposition}[Semiclassical moment structure]
\label{sc:moment-structure}
For every fixed integer $n\geq0$, we have the Taylor expansions at
$h=0$
\begin{dmath}\label{sc:moment-polynomials}
\frac{m_n(h)}{2^n}={
\sum_{r=0}^\infty p_r(n)h^r,\qquad
\ln\frac{m_n(h)}{2^n}=\sum_{r=1}^\infty P_r(n)h^r}
\end{dmath},
with $\deg p_r\leq2r$ and $\deg P_r\leq r+1$.
In particular,
\begin{dmath}\label{sc:first-moment-polynomial}
p_1(n)={
\frac{11n^2+21n}{8},\qquad
m_n(h)\leq2^n\ee^{h(2n^2+3n)}}
\end{dmath}.
Every positive realization of these moments satisfies, for
each fixed $M\geq1$,
\begin{dmath}\label{sc:centered-asymptotics}
\begin{gathered}[b]
\mathbb E[(V_h-2)^{2M}]
=(2M-1)!!\,11^Mh^M+O_M(h^{M+1}),\\
\mathbb E[(V_h-2)^{2M+1}]=O_M(h^{M+1})
\end{gathered}
\end{dmath},
and, with $B_M=8M^2+6M$,
\begin{dmath}\label{sc:centered-bound}
\mathbb E[(V_h-2)^{2M}]
\leq16^M\ee^{hB_M}\frac{(hB_M)^M}{M!}
\end{dmath}.
Thus $(V_h-2)/\sqrt h$ converges in distribution to a
centred Gaussian of variance $11$, while its ordinary
cumulants satisfy $\kappa_r(V_h)=O(h^{r-1})$ for $r\geq2$.
\end{proposition}

The proof in Appendix~\ref{app:semiclassical-moments}
starts from $p_r(n)=\mathbb E_\varepsilon[S_n^r]/r!$.
Counting the indices in these products gives the polynomial
degree bounds; finite differences of $p_r$ give the centred
moments.

Concentration at $V=2$ suggests that the leading term of the expansion in $h$ of the auxiliary
completion is $(1-2z)^{-1}$. Its higher coefficients are
\begin{dmath}\label{sc:aux-coefficients}
F_r(z)=p_r(z\partial_z)\frac1{1-2z}
\end{dmath},
obtained by summing $\sum_{n\geq0}2^np_r(n)z^n$ for
$|2z|<1$ and taking the rational continuation.

\begin{theorem}[Auxiliary Gevrey estimate]
\label{sc:aux-gevrey}
For every $K\Subset\Omega$, there is $R_K>0$ such that,
for every positive realization of the prescribed moments,
every $N\geq1$ and $h>0$,
\begin{dmath}\label{sc:aux-gevrey-bound}
\sup_{z\in K}\left|
H_{\ee^{-h}}(z)-\sum_{r=0}^{N-1}F_r(z)h^r\right|
\leq C_KR_K^NN!h^N
\end{dmath},
where $C_K$ is defined in \eqref{col:rational-bound}.
In particular,
\begin{dmath}\label{sc:aux-first-terms}
H_{\ee^{-h}}(z)=\frac1{1-2z}
+h\frac{z(8-5z)}{(1-2z)^3}+O_K(h^2)
\end{dmath}.
\end{theorem}

Appendix~\ref{app:semiclassical-moments} proves the estimate
by a finite resolvent expansion around $V_h=2$ and gives
an explicit choice of $R_K$ in \eqref{sc:aux-constants}.
Since the coefficients depend only on the moments, all their
positive realizations have the same expansion. Optimizing
the truncation order shows that the corresponding auxiliary
completions differ by $O_K(\ee^{-c_K/h})$ off the cut.

\subsection{Uniform MMR expansion of the coloured completion}

Keep $w_0=-hx$ fixed and write
\begin{dmath}\label{sc:scaled-colour}
J_h(w_0,z)\defeq{
J_{\ee^{-h},-w_0/h}(z),\qquad
a(w_0)\defeq\ee^{w_0}+\ee^{-w_0}-2}
\end{dmath}.
For each fixed $m$, the coefficient
$a_m(h,w_0)m_m(h)$, with
$a_m(h,w_0)=(\ee^{-h+w_0},\ee^{-h-w_0};\ee^{-h})_m$,
is entire in $h$ and has constant term $[-2a(w_0)]^m$.
We define the candidate semiclassical coefficients by
\begin{dmath}\label{sc:mmr-coefficients}
G_r(w_0,z)=\sum_{m=0}^\infty
z^m[h^r]\bigl(a_m(h,w_0)m_m(h)\bigr)
\end{dmath},
where $[h^r](\cdot)$ extracts the Taylor coefficient at $h=0$
with $m,w_0$ fixed. The first two are
\begin{dmath}\label{sc:mmr-first-terms}
G_0={\frac1{1+2a(w_0)z},\qquad
G_1=-\frac{a(w_0)z[6+5a(w_0)z]}
{[1+2a(w_0)z]^3}}
\end{dmath}.
To pass from these coefficient calculations to the completed
function, apply \eqref{col:subtracted-barnes} with
$x=-w_0/h$. For $N\geq1$, set $\gamma_N=N-\tfrac12$
and require $N+\tfrac12>|\RE w_0|/h$. Then
\begin{dmath}\label{sc:projected-barnes}
J_h(w_0,z)=\sum_{m=0}^{N-1}a_m(h,w_0)m_m(h)z^m
+R_{N,h}(w_0,z)
\end{dmath},
with
\begin{dmath}\label{sc:barnes-remainder}
R_{N,h}(w_0,z)=\frac1{2\pi\ii}
\int_{\gamma_N-\ii\infty}^{\gamma_N+\ii\infty}
j_R(t;z)c_q(t)\mathfrak a_q(t,-w_0/h)\,\dd t
\end{dmath}.
Choose $N=\lceil T/h\rceil$ with $T>|\RE w_0|$.
The finite polynomial then retains all indices up to order
$h^{-1}$. We expand its terms with $N$ held fixed and
estimate the exact remainder using the equivalent weighted
Cauchy representation. This separates the coefficient
calculation from the control of the full pairing.

Appendix~\ref{app:semiclassical-colour} defines the sufficient
joint domain $\mathcal D$ in \eqref{sc:joint-domain}:
a pair $(w_0,z)$ belongs to $\mathcal D$ if there exists
$T>|\RE w_0|$ such that $\Phi_T(w_0,z)<0$.
With $N=\lceil T/h\rceil$, this inequality makes the exact
remainder exponentially small as $h\to0^+$.
For example, the choice $T=0.2$ gives the explicit inclusion
\begin{dmath}\label{sc:explicit-domain}
\left\{(w_0,z):|w_0|\leq0.1,\qquad
0<|z|\leq2\right\}\subset\mathcal D
\end{dmath}.
This region includes $z=1$ for complex scaled colours
near zero.

To state estimates uniformly up to both sides of the
positive ray, we use the reference-sheet coordinates
$z=s\ee^{\ii\theta}$, with $s>0$ and $-2\pi<\theta<0$,
and adjoin the two endpoints as distinct boundary points.
The endpoint $\theta=-2\pi$ represents the upper lateral
value, while $\theta=0$ represents the lower one.
We therefore define
\begin{dmath*}
\mathcal D^\partial\defeq{
\left\{(w_0,s,\theta)\in
\mathbb C\times(0,\infty)\times[-2\pi,0]:
(w_0,s\ee^{\ii\theta})\in\mathcal D\right\}
}
\end{dmath*}.
Since $\Phi_T$ depends on $z$ only through $|z|$,
this membership condition is equivalent to the existence
of $T>|\RE w_0|$ with $\Phi_T(w_0,s)<0$.
The set $\mathcal D^\partial$ thus contains the admissible
interior points together with both lateral boundary copies.

\begin{theorem}[Uniform MMR expansion]
\label{sc:mmr-theorem}
For every fixed integer $r\geq0$, the sum over $m$ in
\eqref{sc:mmr-coefficients} converges normally on
$\mathcal D$ and defines a holomorphic function
$G_r(w_0,z)$. For every compact
$\mathcal K\Subset\mathcal D\cap(\mathbb C\times\Omega)$,
there are $C,A,h_0>0$ such that
\begin{dmath}\label{sc:mmr-bound}
\sup_{(w_0,z)\in\mathcal K}\left|
J_h(w_0,z)-\sum_{r=0}^{L-1}G_r(w_0,z)h^r\right|
\leq CA^LL!h^L
\end{dmath}
for every $L\geq1$ and $0<h<h_0$.
The off-cut estimate holds for every completion obtained
by pairing the colour kernel with a positive realization
of the prescribed moments. For the selected state, for every compact
$\mathcal K^\partial\subset\mathcal D^\partial$
there are $C,A,h_0>0$ such that
\begin{dmath*}
\sup_{(w_0,s,\theta)\in\mathcal K^\partial}
\left|
\widetilde J_{\ee^{-h},-w_0/h}(s,\theta)
-\sum_{r=0}^{L-1}
G_r(w_0,s\ee^{\ii\theta})h^r
\right|
\leq CA^LL!h^L
\end{dmath*}
for every $L\geq1$ and $0<h<h_0$.
\end{theorem}

\begin{proof}
First work on a compact subset of a fixed $\mathcal D_T$.
For each target $h>0$, choose $N=\lceil T/h\rceil$.
We hold this integer fixed while Taylor expanding the
retained terms in an auxiliary variable $\zeta$ at zero,
and then set $\zeta=h$.
There are three errors to control: the exact remainder
$R_{N,h}$, the Taylor remainders of the terms with $m<N$,
and the coefficient tails with $m\geq N$ needed to
recover the full sums defining $G_r$.

The strict inequality $\Phi_T<0$ and
\eqref{sc:large-index-bound} give
$R_{N,h}=O(\ee^{-c/h})$ uniformly off the cut.
This estimate uses only positivity and the prescribed
moment $m_N(h)$, so it holds for every positive
realization of the moments.
For the selected state, \eqref{sc:weighted-global-bound}
extends the estimate uniformly to both lateral boundaries.
Its additional factor $h^{-1}$ is absorbed by reducing $c$.

For the retained terms, the Cauchy estimates
\eqref{sc:disk-bound}--\eqref{sc:cauchy-m} use discs
of radius proportional to $m^{-1}$ in the expansion
variable. They bound the $L$th Taylor remainder by
a constant times $\gamma^m(mh/\delta)^L$, where
$0<\gamma<1$ and $\delta>0$ are uniform on the compact
parameter set. Summing over $m$ gives a factorial bound
because
\begin{dmath*}
\sum_{m=1}^\infty m^L\gamma^m
\leq\frac{L!}{(1-\gamma)^{L+1}}
\end{dmath*}.

The estimates at $\zeta=0$ hold for every $m$ and prove
normal convergence of the sum defining each $G_r$.
They also control the difference between the finite
coefficient sums with $m<N$ and the full sums.
Indeed, for $m\geq N$ one has $hm\geq T\geq\delta$,
so the omitted terms through order $L-1$ satisfy
the same factorial bound after increasing the
constant raised to the power $L$.

Finally, $\ee^{-c/h}\leq L!(h/c)^L$ absorbs the exact
remainder into the asserted estimate.
The detailed bounds are given in
Appendix~\ref{app:semiclassical-colour}.
A finite cover handles compact subsets of the union
$\mathcal D$ and of its lifted version
$\mathcal D^\partial$.
\end{proof}

The boundary estimate remains uniform when the distance
from $z$ to either side of the cut depends on $h$.
In the region \eqref{sc:explicit-domain}, choosing
$N=\lceil0.2/h\rceil$ gives
$R_{N,h}=O(\ee^{-0.1/h})$ uniformly up to both lips.
Here $R_{N,h}$ is the exact remainder after retaining
$N$ terms of the series in $z$, with their full
$h$-dependence.

Taking $L=2$ in Theorem~\ref{sc:mmr-theorem} and inserting
the coefficients \eqref{sc:mmr-first-terms} gives, at $z=1$,
\begin{dmath}\label{sc:lateral-one}
J_{h,\pm}(w_0,1)=\frac1{1+2a(w_0)}
-h\frac{a(w_0)[6+5a(w_0)]}{[1+2a(w_0)]^3}
+O(h^2)
\end{dmath}
uniformly for $|w_0|\leq0.1$, with the all-orders
bound \eqref{sc:mmr-bound}.
For real $w_0$, the complex-colour penalty in
\eqref{sc:domain-functions} vanishes.
The limiting choice $T\downarrow|w_0|$ then gives the
simpler sufficient condition \eqref{sc:real-domain},
namely $2|z|\ee^{2|w_0|}a(w_0)<1$.
At $z=1$, this includes
$|w_0|<0.4480121529986\ldots$.
These are sufficient regions, without a claim of maximality.

For a common admissible choice of $N$, the exact
decompositions of the two lateral values have the same
finite polynomial. Hence
\begin{dmath*}
J_{h,+}(w_0,s)-J_{h,-}(w_0,s)
=
R_{N,h,+}(w_0,s)-R_{N,h,-}(w_0,s)
\end{dmath*},
where $R_{N,h,\pm}$ are the two lateral values of the
exact remainder. Their exponential estimates give
\begin{dmath}\label{sc:exponential-jump}
J_{h,+}(w_0,s)-J_{h,-}(w_0,s)=O(\ee^{-c/h})
\end{dmath}
uniformly on compact positive-ray portions of the domain.
Two positive realizations of the prescribed moments also
have the same finite polynomial. Their colour transforms
are therefore exponentially close on off-cut compact
subsets, where both exact remainders obey the moment bound.

An expansion with the coefficients $G_r$ cannot hold
for arbitrary $(w_0,z)$.
This already follows from the terminating Habiro
polynomials, as the following sequence at fixed
scaled colour shows.
\begin{proposition}\label{sc:global-obstruction}
Let $W,r>0$, $x=N$ and $q_N=\ee^{-W/N}$.
If $2a(-W)r\geq1$, then
\begin{dmath}\label{sc:integer-divergence}
J_{q_N,N}(-r)\longrightarrow{+\infty
\qquad(N\to\infty)}
\end{dmath}.
\end{proposition}

\begin{proof}
Put $h_N=W/N$. Then $q_N=\ee^{-h_N}$ and the scaled
colour is fixed: $-h_NN=-W$.
For $m<N$,
\begin{dmath*}
(q_N^{1+N},q_N^{1-N};q_N)_m
=
\prod_{j=1}^m
(1-q_N^{N+j})(1-q_N^{j-N})
\end{dmath*}.
Each first factor is positive and each second factor is
negative. The colour factor therefore has sign $(-1)^m$,
which is cancelled by the sign of $(-r)^m$.
All summands in \eqref{col:integer-J} are consequently
nonnegative.

For fixed $m$, the colour factor tends to $[-a(-W)]^m$,
while $m_m(h_N)\to2^m$.
For every fixed integer $M\geq0$ and $N>M$, we may
therefore retain the first $M+1$ nonnegative terms.
Taking the lower limit gives
\begin{dmath*}
\liminf_{N\to\infty}J_{q_N,N}(-r)
\geq
\sum_{m=0}^M[2a(-W)r]^m
\end{dmath*}.
If $2a(-W)r\geq1$, these partial sums tend to infinity
as $M\to\infty$, proving \eqref{sc:integer-divergence}.
\end{proof}

The proposition shows that a restriction on the joint parameters is essential: at some fixed scaled colours and values of \(z\), the terminating Habiro polynomials diverge in the semiclassical limit even though the rational continuation of the leading MMR coefficient remains finite.

For example, $W=\ln2$ and $r=2$ give $a(-W)=1/2$.
The rational expression \eqref{sc:mmr-first-terms}
for $G_0$ then has value $-1$ at
$(w_0,z)=(-\ln2,-2)$, although
$J_{\ee^{-(\ln2)/N},N}(-2)\to+\infty$.
Thus rational continuation of the leading coefficient
does not by itself extend the asymptotic expansion
to arbitrary parameters.
The obstruction follows from the terminating Habiro
polynomials and therefore applies to every completion
that reproduces those polynomials.

Theorem~\ref{sc:mmr-theorem} establishes an asymptotic
expansion of Gevrey order at most 1 as $h\to0^+$,
uniformly on the stated parameter sets.
This classification concerns the semiclassical variable
$h$, whereas the original divergent series is in $z$
at fixed $q$.
Sectorial analyticity and Borel summability in complex
$h$ require separate arguments.

The coefficients are determined by the prescribed moments,
and the two lateral determinations of the selected
completion share the same expansion.
Their exponentially small difference, divided by
$2\pi\ii$, is the positive-ray restriction of the exact
carrier constructed in Section~\ref{sec:colour}.
Section~\ref{car:section} determines the semiclassical
action and fluctuations of that already constructed carrier.

\section{Semiclassical structure of the carrier}\label{car:section}

We now analyse the small-$h$ behaviour of the exact carrier
constructed in Section~\ref{sec:colour}, at the Jones
specialization $z=1$.
We first retain its zeros at terminating colours in an exact
theta factor and reduce the quotient to one Gaussian integral,
with exponentially small relative error.
Its real saddle then determines the curve, action, Hessian
and fluctuations. At zero scaled colour, a reciprocal relation
with a convergent $q$-series connects the normalized
fluctuation series to all orders.

Throughout this section, $q=\ee^{-h}$, $h>0$, and
$X=\ee^{w_0}=q^x$, with $x=-w_0/h$.
For $s>0$, write the positive-ray restriction of the carrier as
\begin{dmath}\label{car:definition}
\mathcal C_h(w_0,s)\defeq{
\widetilde{\mathcal C}_{q,-w_0/h}(s,0)
=\frac{J_{q,-w_0/h,+}(s)-J_{q,-w_0/h,-}(s)}{2\pi\ii}}
\end{dmath}.
With $A_h(w_0)=A_q(-w_0/h)$ and
$b_k(h,w_0)=b_k(q,-w_0/h)$, the density formula becomes
\begin{dmath}\label{car:density-series}
\mathcal C_h(w_0,s)
=A_h(w_0)\sum_{k=0}^\infty
q^kb_k(h,w_0)\rho_q(kh-\ln s)
\end{dmath}.
These exact identities hold for complex $w_0$;
the subsequent saddle analysis concerns real $w_0$.

\subsection{Reduction to a one-dimensional Gaussian integral}

To prepare the exact carrier for saddle analysis, we first
separate its colour zeros. For real scaled colour, the
remaining factor is a positive sum. A theta identity and
Poisson summation simplify its summands with exponentially
small relative error, uniform in the indices. Positivity
carries this bound to the whole sum. Gaussian integral
representations then separate the coupled indices, allowing
the sums to be performed explicitly. One of the two
resulting integrals is evaluated exactly, leaving a single
integral for the subsequent analysis.

At $s=1$, the prefactor $A_h(w_0)$ contains the zeros
at terminating colours. Its modular transformation isolates them in a normalized
Jacobi theta factor, using the product convention
\eqref{car:theta-elimination}. Put $q^\vee=\ee^{-4\pi^2/h}$ and define
\begin{dmath}\label{car:theta-factor}
\mathcal T_h(w_0)\defeq
\frac{h\sin(\pi w_0/h)}{2\pi\sinh(w_0/2)}
(q^\vee\ee^{2\pi\ii w_0/h},
q^\vee\ee^{-2\pi\ii w_0/h};q^\vee)_\infty
\end{dmath},
with the quotient continued at its removable points
$w_0\in2\pi\ii\mathbb Z$.
The Jacobi transformation gives
\begin{dmath}\label{car:A-modular}
A_h(w_0)=\frac{2\pi}{h}\mathcal T_h(w_0)
\exp\left[\frac{w_0^2/2-\pi^2/3}{h}+\frac h{12}\right]
\end{dmath}.
Thus $\mathcal T_h(0)=(q^\vee;q^\vee)_\infty^2$, whereas
$\mathcal T_h(-hn)=0$ for every nonzero integer $n$.
We retain these exact zeros and expand only the quotient.

For real $w_0$ and $\sigma>|w_0|$, introduce
\begin{dmath}\label{car:reduced-integral}
\mathcal I_h(w_0)\defeq
\frac1{\ii\sqrt{\pi h}}
\int_{\sigma-\ii\infty}^{\sigma+\ii\infty}
\frac{\ee^{s^2/h}}
{(q^{1/2}\ee^{-s},q^{1/2}X\ee^{-s},
q^{1/2}X^{-1}\ee^{-s};q)_\infty}\,\dd s
\end{dmath}.

\begin{theorem}[Gaussian reduction of the carrier]
\label{car:reduction-theorem}
The integral \eqref{car:reduced-integral} is positive and
independent of $\sigma$ in the indicated range.
Uniformly on compact real $w_0$-intervals,
\begin{dmath}\label{car:reduction}
\frac{\mathcal C_h(w_0,1)}{\mathcal T_h(w_0)}
=\frac{\sqrt\pi}{h^{3/2}}
\exp\left[\frac{3w_0^2/2-\pi^2/3}{h}-\frac{7h}{6}\right]
\mathcal I_h(w_0)
\left[1+O(\ee^{-2\pi^2/h})\right]
\end{dmath}
as $h\to0^+$. At zeros of $\mathcal T_h$, substitute
\eqref{car:A-modular} into \eqref{car:density-series}
and cancel $\mathcal T_h$ before evaluating the quotient.
\end{theorem}

The proof is given in Appendix~\ref{app:carrier-reduction}.

\subsection{The real saddle and its fluctuations}

To find the saddle, expand the logarithms of the three
reciprocal products in \eqref{car:reduced-integral}. For
$\RE s>|w_0|$,
\begin{dmath}\label{car:half-shift-expansion}
\log\frac1{(q^{1/2}\ee^{-s};q)_\infty}
\sim\frac{\operatorname{Li}_2(\ee^{-s})}{h}
+\sum_{m=1}^\infty
\frac{B_{2m}(1/2)}{(2m)!}
h^{2m-1}\operatorname{Li}_{2-2m}(\ee^{-s})
\end{dmath}.
Here $B_j$ denotes the $j$th Bernoulli polynomial, and
$\operatorname{Li}_2(\zeta)=\sum_{n\geq1}\zeta^n/n^2$
for $|\zeta|<1$ is the classical dilogarithm.
The logarithm is fixed by the exact series
$\sum_{n\geq1}\ee^{-ns}/[2n\sinh(nh/2)]$.
Expanding its denominator gives only odd powers of $h$.
Together with the Gaussian, the three products yield
the leading exponent $\mathcal F_{w_0}(s)/h$, where
\begin{dmath}\label{car:phase}
\mathcal F_{w_0}(s)\defeq
s^2+\operatorname{Li}_2(\ee^{-s})
+\operatorname{Li}_2(X\ee^{-s})
+\operatorname{Li}_2(X^{-1}\ee^{-s})
\end{dmath}.

On the real interval $s>|w_0|$, this phase is strictly
convex, and
\begin{dmath*}
\mathcal F_{w_0}'(s)
=2s+\ln\bigl[(1-\ee^{-s})(1-X\ee^{-s})
(1-X^{-1}\ee^{-s})\bigr]
\end{dmath*}
increases from $-\infty$ to $+\infty$, so there is a unique
real minimum $s_*(w_0)$. With $\xi=\ee^{-s_*}$, its
stationary equation becomes
\begin{dmath}\label{car:saddle-curve}
P(\xi,w_0)\defeq{
(1-\xi)(1-X\xi)(1-X^{-1}\xi)-\xi^2=0,
\qquad 0<\xi<\ee^{-|w_0|}}
\end{dmath}.
Including the exponential prefactor in
\eqref{car:reduction}, the saddle value gives the action,
and its curvature gives the Gaussian factor:
\begin{dmath}\label{car:action-hessian}
\begin{gathered}[b]
V(w_0)=\operatorname{Li}_2(\xi)
+\operatorname{Li}_2(X\xi)+\operatorname{Li}_2(X^{-1}\xi)
+(\ln\xi)^2+\frac32w_0^2-\frac{\pi^2}{3},\\
\mathfrak d(w_0)=2+\frac{\xi}{1-\xi}
+\frac{X\xi}{1-X\xi}+\frac{X^{-1}\xi}{1-X^{-1}\xi}
=-\frac{\partial_\xi P(\xi,w_0)}{\xi}>0
\end{gathered}
\end{dmath}.
Thus $V=\mathcal F_{w_0}(s_*)+3w_0^2/2-\pi^2/3$
and $\mathfrak d=\mathcal F_{w_0}''(s_*)$.

\begin{theorem}[Carrier saddle expansion]
\label{car:saddle-theorem}
On every compact real $w_0$-interval, the quotient in
\eqref{car:reduction} has the uniform Poincar\'e expansion
\begin{dmath}\label{car:saddle-expansion}
\frac{\mathcal C_h(w_0,1)}{\mathcal T_h(w_0)}
\sim\sqrt{\frac{2\pi}{\mathfrak d(w_0)}}
\,h^{-3/2}\ee^{V(w_0)/h}
\sum_{r=0}^\infty c_r(w_0)h^r
\end{dmath},
where $c_0(w_0)=1$. The coefficients are even real-analytic
functions of $w_0$ and rational functions of $X$ and
$\xi$ on \eqref{car:saddle-curve}.
\end{theorem}

\begin{proof}
Shift the contour to $\RE s=s_*$. The inequality
$|1-a\ee^{-\ii y}|\geq1-a$ for $0<a<1$ and the Gaussian
bound the modulus of the integrand at $s_*+\ii y$ by
its value at $s_*$ times $\ee^{-y^2/h}$.
In the vertical coordinate $s=s_*+\ii\sqrt h\,t$,
the positive curvature gives the negative quadratic
exponent $-\mathfrak d t^2/2$.
Gaussian integration gives the leading term
$\sqrt{2/\mathfrak d}\,\ee^{\mathcal F_{w_0}(s_*)/h}$
and its corrections; odd moments vanish.
Appendix~\ref{app:carrier-coefficients} gives uniform
remainders and coefficients. Combining with
\eqref{car:reduction} proves the result.
\end{proof}

The curve \eqref{car:saddle-curve} agrees with the deformed
$5_2$ flat-connection curve in \cite[Eq.~(233)]{GGM2023}.
On this curve,
$\mathfrak d=\xi-(1+X+X^{-1})\xi^{-1}+2\xi^{-2}$,
which is the determinant in \cite[Eq.~(235)]{GGM2023}.

At $w_0=0$, set $\xi=\xi(0)$, $V=V(0)$
and $c_r=c_r(0)$.
The root satisfies $(1-\xi)^3=\xi^2$, and
\begin{dmath}\label{car:zero-data}
\begin{gathered}[b]
\xi=0.4301597090019467\ldots,\\
\delta\defeq\mathfrak d(0)=5-3\xi+3\xi^2
=4.264632998740078\ldots,\\
V=3\operatorname{Li}_2(\xi)+(\ln\xi)^2-\frac{\pi^2}{3}
=-1.113454552473924\ldots
\end{gathered}
\end{dmath}.
This action agrees with the real-connection value in
\cite[Eqs.~(189)--(190)]{GGMnW2025}.
Remove the leading exponential and Gaussian factors by
\begin{dmath}\label{car:R-normalization}
\left\{
\mathcal R(h)\defeq
\sqrt{\frac{\delta}{2\pi}}h^{3/2}
\ee^{-V/h}\mathcal C_h(0,1)
\sim\widehat{\mathcal R}(h)
=\sum_{r=0}^\infty c_rh^r
\right\}
\end{dmath}.
The factor $\mathcal T_h(0)=1+O(\ee^{-4\pi^2/h})$
contributes no powers of $h$. The first two corrections are
\begin{dmath}\label{car:first-coefficients}
\begin{gathered}[b]
c_1=-\frac{1452\xi^2-1254\xi+15949}{24\cdot23^2}
=-1.234897132464759\ldots,\\
c_2=\frac{2124948\xi^2-2258148\xi+11651375}
{2^7\cdot3^2\cdot23^3}
=0.790018703390013\ldots
\end{gathered}
\end{dmath}.
They agree with \cite[Eq.~(191)]{GGMnW2025} after formal
reversal $h\mapsto-h$. The Gaussian coefficient
\eqref{car:first-G}, computed before multiplication by
$\ee^{-7h/6}$, agrees with the real-root value in
\cite[Eq.~(238)]{GGM2023}.
Identifying a Chern--Simons amplitude also requires
its integration cycle and normalization.

\subsection{An all-orders relation with a convergent $q$-series}

The zero-colour fluctuation series admits an all-orders
relation to the convergent $q$-series
$B(h)=H_0^{(0)}(q)$ of \cite[Eq.~(160)]{GGMnW2025}.
Define
\begin{dmath}\label{car:block}
B(h)\defeq{
\sum_{n=0}^\infty
\frac{q^{n(n+1)}}{(q;q)_n^3},\qquad
\mathcal P(h)\defeq\frac{2\pi\sqrt\delta}{h}
\ee^{(V-\pi^2/6)/h}B(h)
}
\end{dmath}.
The normalization removes the leading exponential and
Gaussian factors of $B$. We write $\widehat{\mathcal P}$
for the formal asymptotic expansion of $\mathcal P$. Writing $Q=(q;q)_\infty$ and
$s_n=h(n+1/2)$ gives the exact rearrangement
\begin{dmath}\label{car:block-reciprocal}
B(h)=\frac{\ee^{h/4}}{Q^3}
\sum_{n=0}^\infty
\ee^{-s_n^2/h}(q^{1/2}\ee^{-s_n};q)_\infty^3
\end{dmath}.
The lattice summand is $\mathcal K_h(s_n)^{-1}$, where
$\mathcal K_h$ is the integrand of $\mathcal I_h(0)$:
\begin{dmath}\label{car:reciprocal-kernel}
\mathcal K_h(s)\defeq
\frac{\ee^{s^2/h}}{(q^{1/2}\ee^{-s};q)_\infty^3}
\end{dmath}.

Reciprocal kernels have opposite leading phases and the same
saddle $s_*$. For the carrier we set $s=s_*+\ii\sqrt h\,t$,
and for $B(h)$ we set $s=s_*+\sqrt h\,t$;
both quadratic exponents are $-\delta t^2/2$.
By \eqref{car:half-shift-expansion}, the formal logarithm
of $\mathcal K_h$ contains only odd powers of $h$,
including $h^{-1}$. Hence $h\mapsto-h$ formally inverts
the kernel and relates the two normalized Gaussian
fluctuation series.

\begin{theorem}[All-orders identity]
\label{car:reciprocal-theorem}
The normalized function admits a Poincar\'e expansion
$\mathcal P(h)\sim\widehat{\mathcal P}(h)$, where
$\widehat{\mathcal P}(h)\in\mathbb Q(\xi)[[h]]$
has constant term one, and
\begin{dmath}\label{car:reciprocal-identity}
\widehat{\mathcal R}(h)
=\ee^{-25h/24}\widehat{\mathcal P}(-h)
\end{dmath}.
The substitution $h\mapsto-h$ is purely formal;
no analytic continuation to negative $h$ is required.
\end{theorem}

\begin{proof}
Let $\widehat{\mathcal G}(h)$ be the Gaussian fluctuation
series of $\mathcal I_h(0)$, normalized to constant term
one in \eqref{car:formal-Gaussian}.
Appendix~\ref{app:reciprocal-block} replaces the localized
lattice sum by $h^{-1}$ times its real integral to every
algebraic order. The latter has fluctuations
$\widehat{\mathcal G}(-h)$.
The prefactors in \eqref{car:reduction} and the eta
transformation \eqref{car:eta} then give
\begin{dmath}\label{car:G-normalizations}
\widehat{\mathcal R}(h)={
\ee^{-7h/6}\widehat{\mathcal G}(h),\qquad
\widehat{\mathcal P}(h)=
\ee^{h/8}\widehat{\mathcal G}(-h)
}
\end{dmath}.
Substituting $-h$ in the second identity proves the result.
\end{proof}

Equivalently, $\ee^{25h/24}\widehat{\mathcal P}(h)
=\widehat{\mathcal R}(-h)$, recovering the comparison of
\eqref{car:first-coefficients} with the coefficients printed
in \cite[Eq.~(191)]{GGMnW2025}.
The prefactor follows from \eqref{car:G-normalizations}.
This all-orders relation concerns formal fluctuations;
it does not assert equality of the analytic functions.

\section{Comparison with a deformed Borel--Laplace completion}\label{cmp:section}

Kashaev, Mangazeev and Mari\~no construct a rectified analytic
interpolation from the same Habiro series \cite{KMM2026}.
We denote it by $J^{\mathrm{KMM}}$ and compare its normalized
lateral difference at zero colour and $z=1$ with that of
the selected completion.

At zero colour, their formula \cite[Eq.~(5.92)]{KMM2026}
takes the form
\begin{dmath}\label{cmp:lateral-structure}
{J_{q,0,\pm}^{\mathrm{KMM}}(1)
=\mathcal A_0(q)+L_\pm\mathcal B_0(q)
+(L_\pm^2+3/h)\mathcal D_0(q),\qquad
L_\pm=\pm\pi\ii/h}
\end{dmath}.
Here $\mathcal D_0$ denotes the quadratic coefficient,
and the signs of $L_\pm$ follow our lateral convention.
Subtracting the two determinations gives
\begin{dmath*}
\mathcal C_h^{\mathrm{KMM}}(0,1)\defeq{
\frac{J_{q,0,+}^{\mathrm{KMM}}(1)-J_{q,0,-}^{\mathrm{KMM}}(1)}
{2\pi\ii}
=\frac{\mathcal B_0(q)}h}
\end{dmath*}.
Their expansion \cite[Eq.~(5.95)]{KMM2026} gives
$\mathcal B_0(q)=13q/32+O(q^2)$.

For our carrier, the exact positive sum
\eqref{car:positive-sum} gives a different leading term.
Together, the two estimates are
\begin{dmath}\label{cmp:small-q-carriers}
{\mathcal C_h(0,1)
=\frac{q^{9/8}}{4\sqrt{2\pi h}}
\bigl(1+O(q^{3/8})\bigr),\qquad
\mathcal C_h^{\mathrm{KMM}}(0,1)
=\frac{13q}{32h}\bigl(1+O(q)\bigr)}
\end{dmath}
as $q\to0^+$, with $h=-\ln q$.
Indeed, $A_q(0)=Q^2$ and
$(-1;q)_\infty=2(-q;q)_\infty$, so the zero-index term
of \eqref{car:positive-sum} is
$q^{9/8}Q^2/(4\sqrt{2\pi h}(-q;q)_\infty)$.
Since $Q^2/(-q;q)_\infty=1+O(q)$, it supplies the first
leading coefficient. For the other terms,
$(q;q)_j\geq Q$ and $(-q^d;q)_\infty\geq1$ for real $d$.
Grouping the triples by $n=\ell+j+k\geq1$ bounds their
relative contribution by a constant times
$\sum_{n\geq1}(n+1)^2q^{n(n+2)/8}=O(q^{3/8})$.

The unequal carriers establish distinct completions of the
same formal Habiro series. KMM's auxiliary lift
$\widetilde H_q^{\mathrm{KMM}}$ is quadratic in the lifted
logarithm of $-z$ \cite[Lemma~7 and Eq.~(B.58)]{KMM2026}.
In its constant-term formula, $|U|=|V|=q^{-1/5}$ gives
single-valued coefficients on fixed contours for
$q^{1/5}<|z|<1$. Thus
$\mathfrak M^3\widetilde H_q^{\mathrm{KMM}}=0$ there,
whereas Theorem~\ref{rec:thm-carrier} gives
$\mathfrak M^3\widetilde H_q\not\equiv0$.
Whether KMM's auxiliary completion satisfies
\eqref{rec:h-equation} is not settled here.
The carrier comparison uses $q\to0^+$, hence
$h\to\infty$; the relative small-$h$ behaviour remains
undetermined.

\section{Conclusions}\label{sec:discussion}

We have constructed an explicit AUF completion of the
$5_2^-$ Habiro series, which at generic colour and fixed $q$
diverges beyond every finite Gevrey order. The selected
coefficient clock determines both the completion and its
exact carrier. Defined by the bare inverse Mellin transform
\eqref{car:mellin} on a sector of the logarithmic covering,
the carrier gives the normalized lateral difference
\eqref{col:J-jump} on the positive ray. It therefore supplies
the nonperturbative aggregate before any decomposition into
exponential contributions; the subsequent semiclassical
analysis resolves the structure of this already determined
object.

The construction also identifies the analytic data needed
for selection. Positivity, integer samples and the auxiliary
recurrence admit distinct clocks. A normalized right tail
and one finite inverse moment select a unique density in
the stated continuous class. The corresponding completion
preserves the exact auxiliary equation and is canonical
relative to these conditions. The distinct KMM completion,
with a different lateral jump, confirms that the formal
Habiro data alone do not fix the analytic reconstruction.

The estimates distinguish two asymptotic regimes. At fixed
$q$, the auxiliary completion has a logarithmic-Gaussian
truncation bound. As $h\to0^+$ at fixed scaled colour, the
two lateral determinations of the selected completion
share a uniform MMR expansion with factorial remainder
bounds on the stated joint domain. Their common perturbative
expansion thus coexists with an exponentially small
difference specified by the exact carrier.

At $z=1$ and real scaled colour, the quotient by the exact
theta factor admits a Gaussian reduction with
exponentially controlled relative error. Its saddle recovers
the deformed flat-connection curve and Hessian. At zero
scaled colour, the action and first fluctuations agree,
in the stated conventions, with the corresponding
real-connection data \cite{GGMnW2025}. Identity~\eqref{car:reciprocal-identity} relates the normalized
formal fluctuations of the carrier to those of the convergent
$q$-series $B(h)$ to all orders.
The unexpanded theta factor preserves the carrier's zeros
at every nonzero integer colour.

These results connect the selected analytic reconstruction
to known semiclassical data. Identifying a physical amplitude
also requires its integration cycle and normalization.
This identification is left to future work, together with other open questions, such as 
sharpening the sufficient joint MMR domain, extending the
construction to complex $h$ to address sectorial summability,
and finding analogous selected clocks for other knot
coefficient sequences.

\appendix

\section{Fixed-\texorpdfstring{$q$}{q} identities and boundary selection}
\label{app:fixed-q}

\subsection{A telescoping certificate for the clock}

Write the integrand of \eqref{rec:clock} as $q^{-3t}W_t(u)/\sqrt{2\pi h}$ and set
\begin{dmath*}
{r=\ee^{-u},\qquad\alpha=q^{1/2-t},\qquad
B(t)=1-q^{t+2}+q^{2t+3}+q^{2t+4}}
\end{dmath*}.
The shift ratios are
\begin{dmath}\label{rec:w-shifts}
\begin{gathered}[b]
\frac{W_t(u+h)}{W_t(u)}
=q^{2t+1/2}\frac{r(r+\alpha)}{r+q^{1/2}},\qquad
\frac{W_{t+1}(u)}{W_t(u)}=r(r+\alpha),\\
\frac{W_{t+2}(u)}{W_t(u)}=r^2(r+\alpha)(r+\alpha/q)
\end{gathered}
\end{dmath}.
For
\begin{dmath}\label{rec:certificate-polynomial}
P_t(r)=(r+q^{3/2})
\left[q^{2t+5/2}r^2+(1+q^{t+3})r
+q^{1/2-t}(1-q^{t+1})\right]
\end{dmath},
direct multiplication verifies
\begin{dmath}\label{rec:telescoping-certificate}
\left[q^{4t+6}r^2(r+\alpha)(r+\alpha/q)
-B(t)r(r+\alpha)-q^{2-t}(1-q^{t+1})\right]W_t(u)
=P_t(qr)W_t(u+h)-P_t(r)W_t(u)
\end{dmath}.
The right side integrates to zero by translation; Gaussian decay controls the polynomial factors. Multiplying by $q^{-3t-3}/\sqrt{2\pi h}$ proves \eqref{rec:clock-recurrence}.

\subsection{Meromorphic density and vertical clock decay}
\label{app:density}

Completing the square in \eqref{rec:density-original} gives
\begin{dmath}\label{rec:density-global}
\rho_q(y)=G_h(y)\sum_{k=0}^\infty
\frac{q^{k(k+2)/8}\ee^{-ky/4}}
{(q;q)_k(-q^{-k/2}\ee^{-y/2};q)_\infty}
\end{dmath}.
For $r=\ee^{-y/2}$, the even and odd parts of $\rho_q/G_h$ are respectively
\begin{dmath}\label{rec:density-even}
S_{\rm e}(y)=\frac1{(-r;q)_\infty}
\sum_{\ell=0}^\infty
\frac{q^{\ell(\ell+1)}}{(q;q)_{2\ell}(-q/r;q)_\ell}
\end{dmath},
\begin{dmath}\label{rec:density-odd}
S_{\rm o}(y)=\frac{q^{3/8}\ee^{-y/4}}{(-q^{-1/2}r;q)_\infty}
\sum_{\ell=0}^\infty
\frac{q^{\ell^2+2\ell}}{(q;q)_{2\ell+1}(-q^{3/2}/r;q)_\ell}
\end{dmath}.
Away from $\Lambda_h$, the products are bounded below on compact sets and the quadratic powers of $q$ give normal convergence. At a possible pole, only one product factor vanishes; multiplying by its local linear factor preserves normal convergence. The even and odd sums have poles only at even and odd $n$, respectively, in \eqref{rec:pole-lattice}.

To exclude cancellation, the first upper-row residues can be computed explicitly:
\begin{dmath}\label{rec:density-residue}
\Res_{y=nh+2\pi\ii}\rho_q(y)=-\ii(-1)^nR_n(q)
\end{dmath},
where
\begin{dmath}\label{rec:positive-residue}
R_n(q)={
\frac{\ee^{\pi^2/(2h)}q^{n(n-1)/2+9/8}}
{\sqrt{2\pi h}\,Q}
\sum_{j=\max(0,\lceil-n/2\rceil)}^\infty
\frac{q^{j^2+(n+1)j}}{(q;q)_j(q;q)_{n+2j}}>0
}
\end{dmath}.
Only terms of \eqref{rec:density-original} with
$k=n+2j\geq0$, $j\geq0$, contribute at $y=nh+2\pi\ii$.
Their reciprocal-product residue is
$2(-1)^jq^{j(j+1)/2}/((q;q)_jQ)$;
the Gaussian and $\ee^{ku_k}$ supply the phases
$-\ii(-1)^j$ and $(-1)^k$.
Conjugation supplies the lower row. Under $y\mapsto y+8\pi\ii$,
only the Gaussian changes, giving \eqref{rec:density-quasi}
and all remaining rows.

For $|\theta|\leq\pi-\epsilon$, comparison of the product factors gives
\begin{dmath*}
\ln|(-\ee^{a+\ii\theta};q)_\infty|
=\frac{a_+^2}{2h}+\frac{a_+}{2}+O_{q,\epsilon}(1),
\qquad a_+=\max(a,0)
\end{dmath*}.
Indeed, subtracting $(a-hj)_+$ from each logarithm leaves uniformly summable tails, while the central factors stay away from zero. Applying this estimate to \eqref{rec:density-even}--\eqref{rec:density-odd} gives the left bound in \eqref{rec:horizontal-density-bounds}. The same estimate in \eqref{rec:density-global} gives the right bound. On the real axis its $k=0$ term tends to one, and the rest is $O_q(\ee^{-y/4})$. This also proves \eqref{rec:normalized-right-tail}.

To obtain the sharp vertical exponent, move the $u$-contour in \eqref{rec:clock} to $\mathbb R-2\pi\ii$ for $\IM t>0$. At the crossed poles $u_j=h(j+3/2)-\pi\ii$,
\begin{dmath*}
\Res_{u=u_j}
\frac{(-\ee^u q^{3/2-t};q)_\infty}{(-\ee^u q^{3/2};q)_\infty}
=-\frac{q^{-jt}(q^{-t};q)_\infty(q^{1+t};q)_j}{(q;q)_jQ}
\end{dmath*}.
Rectangles with vertical sides avoiding the pole abscissae are justified by Gaussian decay. The shifted integral is $O_{I,q}(\ee^{-4\pi\tau})$, and the residue sum gives
\begin{dmath}\label{rec:clock-upper-asymptotic}
{c_q(\sigma+\ii\tau)
=\ee^{2\pi\ii(\sigma+\ii\tau)}\mathcal A_q(\sigma+\ii\tau)
+O_{I,q}(\ee^{-4\pi\tau}),\qquad\tau\to+\infty}
\end{dmath},
with
\begin{dmath}\label{rec:residue-amplitude}
\mathcal A_q(t)=
\sqrt{\frac{2\pi}{h}}\frac{\ee^{\pi^2/(2h)}q^{9/8}}Q
(q^{-t};q)_\infty
\sum_{j=0}^\infty\frac{(q^{1+t};q)_j}{(q;q)_j}
(-1)^jq^{j(j-1)/2+(2+t)j}
\end{dmath}.
The normally convergent amplitude is entire and
$2\pi\ii/h$-periodic. The upward shift gives the
lower-half-plane formula with the same amplitude and
factor $\ee^{-2\pi\ii t}$.
Periodicity proves \eqref{rec:clock-vertical-bound}.
Since $\mathcal A_q(-1)>0$, the amplitude cannot vanish
on a whole vertical line, and a nonzero value repeats
periodically. This proves optimality.

\subsection{The boundary-selection proof}
\label{app:selection}

\paragraph{The strict nonuniqueness example.}
The periodized hyperbolic secant in \eqref{sel:periodized-sech} is meromorphic with simple poles at $mh+(2j+1)\pi\ii$, $h$-periodic, and $4\pi\ii$-periodic. On $\mathbb R$ it is positive, bounded above and below, and nonconstant; Poisson summation gives
\begin{dmath*}
\mathscr A_h(u)=\frac{2\pi}{h}
\sum_{\ell=-\infty}^\infty
\sech(2\pi^2\ell/h)\ee^{2\pi\ii\ell u/h}
\end{dmath*}.
Let $\rho_q^{\rm e}=G_hS_{\rm e}$ and $\rho_q^{\rm o}=G_hS_{\rm o}$. The density obtained from the inserted clock is
\begin{dmath}\label{sel:inserted-density}
\rho_{q,A}(y)=P_h((3h-y)/2)\rho_q^{\rm e}(y)
+P_h((4h-y)/2)\rho_q^{\rm o}(y)
\end{dmath}.
It is positive and comparable to $\rho_q$ on the real axis, so all real exponential moments are finite. Equation~\eqref{sel:tilted-insertion} preserves the integer moments, and $h$-periodicity preserves \eqref{rec:telescoping-certificate}; hence both exact equations hold.

In each product in \eqref{sel:inserted-density}, the multiplier
and density have poles at opposite parities of $n$ in
$\Lambda_h$, so no double poles occur. The $4\pi\ii$-periodicity of $P_h$ preserves \eqref{rec:density-quasi}. To retain the exact vertical bound, shift the inserted $u$-contour to $\IM u=-\pi-\epsilon$ for $0<\epsilon<\pi$. The crossed simple poles lie in the disjoint sets $h\mathbb Z-\pi\ii$ and $h(\mathbb Z_{\geq0}+3/2)-\pi\ii$. Factorwise product estimates bound their residues by
$C_I\exp(-a^2/(2h)+C_I|a|)\ee^{-2\pi\tau}$, where $a$ is the pole abscissa and $\RE t\in I$. The summed residues are $O_I(\ee^{-2\pi\tau})$, and the shifted integral is $O_I(\ee^{-2(\pi+\epsilon)\tau})$. The upper shift treats $\tau<0$.

Finally, $\rho_q^{\rm e}/G_h\to1$ and $\rho_q^{\rm o}/G_h=O(\ee^{-y/4})$ give the nonconstant right-tail multiplier stated in Section~\ref{sel:section}. Thus the densities, and by Fourier uniqueness their clocks, are distinct. This proves Proposition~\ref{sel:strict-counterexample}.

\paragraph{Proof of boundary selection.}
We first construct a solution that decays faster than $G_h$ at $+\infty$, then show that every such solution is its periodic multiple. Its left tail will exclude the required inverse moment. Set
\begin{dmath}\label{sel:fast-ansatz}
\left\{\eta_*(y)=E_h(y)f_q(\ee^{-y}),\qquad
E_h(y)=\exp\!\left(-\frac{y^2}{2h}+\frac y2+\frac{\pi\ii y}{h}\right)\right\}
\end{dmath}.
Since $E_h(y+kh)/E_h(y)=(-1)^k\ee^{-ky}q^{k(k-1)/2}$, the equation $\mathcal D_h\eta_*=0$ reduces to
\begin{dmath}\label{sel:fast-functional}
f_q(v/q)-f_q(v)+v(f_q(v)-qf_q(qv))
-q^2(1+q)v^2f_q(q^2v)+q^7v^3f_q(q^4v)=0
\end{dmath}.
Set $f_q(v)=\sum_{n=0}^\infty(-1)^nq^{n(n+1)/2}\beta_nv^n$, with $\beta_0=\beta_1=1$ and $\beta_{-1}=\beta_{-2}=0$. Coefficient comparison gives
\begin{dmath}\label{sel:b-recurrence}
{\beta_n=\beta_{n-1}+
\frac{(1+q)q^{n-1}\beta_{n-2}+q^{2n-2}\beta_{n-3}}{1-q^n},
\qquad n\geq2}
\end{dmath}.
The sequence is positive and increasing, and
$\beta_n\leq(1+\alpha_n+\gamma_n)\beta_{n-1}$, where
$\alpha_n=(1+q)q^{n-1}/(1-q^n)$ and $\gamma_n=q^{2n-2}/(1-q^n)$ are summable. Thus
\begin{dmath}\label{sel:b-limit}
{\beta_n\uparrow\beta_\infty>0,\qquad
0\leq\beta_\infty-\beta_n\leq C_qq^n}
\end{dmath}.
The Gaussian coefficient bound proves entirety of $f_q$ and hence of $\eta_*$. Also $f_q(0)=1$, and $\eta_*/G_h\to0$ at the real right boundary.

We now classify the continuous solutions with $\eta/G_h\to0$ at $+\infty$. Normalizing $u=\eta/G_h$ gives
\begin{dmath}\label{sel:normalized-equation}
u(y+4h)-u(y)+q^{3/8}\ee^{-y/4}u(y+h)
-(1+q)\ee^{-y/2}u(y+2h)+\ee^{-y}u(y)
-q^{-1/8}\ee^{-3y/4}u(y-h)=0
\end{dmath}.
On the orbit $y=s+nh$, its five-dimensional companion matrix has the form $A_0+O(q^{n/4})$, with distinct limiting eigenvalues $0,1,-1,\ii,-\ii$. Diagonalize $A_0$ and remove the four unit rotations. The coordinates $(w_n,z_n)\in\mathbb C^4\times\mathbb C$ then satisfy
\begin{dmath}\label{sel:stable-estimates}
\left\{|w_{n+1}-w_n|\leq Cq^{n/4}(|w_n|+|z_n|),\qquad
|z_{n+1}|\leq Cq^{n/4}(|w_n|+|z_n|)\right\}
\end{dmath}.
For a decaying solution, put $M_N=\sup_{n\geq N}\max(|w_n|,|z_n|)$. Telescoping the first estimate from $w_n\to0$ bounds all $w_n$, $n\geq N$, by $C'q^{N/4}M_N$; the second gives the same bound for $z_n$, $n>N$. Hence
\begin{dmath*}
M_N\leq\max\bigl(|z_N|,C'q^{N/4}M_N\bigr)
\end{dmath*}.
For large $N$, $z_N=0$ therefore forces the solution to vanish. The decaying solution space on each orbit has dimension at most one, and $\eta_*$ supplies a nonzero member. The coefficient of $u(y-h)$ never vanishes, so equality propagates backward. Since $\eta_*$ is nonzero far to the right, the ratio is continuous there and extends periodically. Thus
\begin{dmath}\label{sel:right-classification}
{\eta(y)=p(y)\eta_*(y),\qquad p(y+h)=p(y),\qquad p\in C(\mathbb R)}
\end{dmath}.

For the left connection, use the Jacobi triple product
\begin{dmath}\label{sel:theta-coefficient}
T_q(v)={
\sum_{k=-\infty}^\infty(-1)^kq^{k(k+1)/2}v^k
=Q(qv,1/v;q)_\infty
}
\end{dmath}.
The function $\Pi_h(y)=\ee^{-y}E_h(y)T_q(\ee^{-y})$ is entire and $h$-periodic; its real zeros are exactly $h\mathbb Z$. For $y=s-Nh$, reindexing the convergent fast series gives
\begin{dmath}\label{sel:reindexed-fast}
\eta_*(s-Nh)=q^NE_h(s)
\sum_{k=-N}^\infty(-1)^k\beta_{N+k}q^{k(k+1)/2}\ee^{-ks}
\end{dmath}.
Equation~\eqref{sel:b-limit} permits replacement of $\beta_{N+k}$ by $\beta_\infty$ with error $O(q^N)$ inside the sum, uniformly for $s$ in a compact set. The omitted negative tail obeys the same bound. Hence
\begin{dmath}\label{sel:left-asymptotic}
{\eta_*(y)=\beta_\infty\ee^y\Pi_h(y)+O(\ee^{2y}),
\qquad y\to-\infty}
\end{dmath},
uniformly over a real period. If $p$ in \eqref{sel:right-classification} is nonzero, continuity and the discrete zeros of $\Pi_h$ imply
\begin{dmath*}
\int_{-Nh}^{-(N-1)h}\ee^{-y}|\eta(y)|\,\dd y
\longrightarrow\beta_\infty\int_0^h|p(s)\Pi_h(s)|\,\dd s>0
\end{dmath*}.
The sum over periods diverges. The alternative condition $\eta=o(\ee^y)$ fails along any orbit with $p\Pi_h\ne0$. This proves Theorem~\ref{sel:boundary-theorem}.

\section{Semiclassical estimates}\label{app:semiclassical}

\subsection{Finite differences and the auxiliary factorial bound}
\label{app:semiclassical-moments}

Put $f_n(h)=m_n(h)/2^n$. The Bernoulli representation
\eqref{sc:bernoulli} can be written as
\begin{dmath*}
S_n=\sum_{i=1}^n(5-2\varepsilon_i)
+\sum_{1\leq i<j\leq n}
(4-2\varepsilon_i-\varepsilon_j+\varepsilon_i\varepsilon_j)
\end{dmath*}.
Its summands have coefficients independent of $n$ and depend
on one or two Bernoulli variables. An $r$-fold product involves
at most $2r$ indices. Counting each equality and order pattern
by its $\binom nd$ order-preserving embeddings proves
$\deg p_r\leq2r$. In the $r$th cumulant of $S_n$, only
connected collections of supports remain. Such a collection
uses at most $r+1$ indices, proving $\deg P_r\leq r+1$.
Directly,
\begin{dmath}\label{sc:S-bounds}
{0\leq S_n\leq2n^2+3n,\qquad
\mathbb E S_n=(11n^2+21n)/8}
\end{dmath}.
Only overlapping supports contribute to the variance, so
$\operatorname{Var}S_n=O(n^3)$. The bounded variables
$S_n/n^2$ therefore converge in every fixed moment to $11/8$,
and
\begin{dmath}\label{sc:leading-polynomial}
[n^{2r}]p_r(n)=\frac{(11/8)^r}{r!}
\end{dmath}.

For $\mu_k(h)=\mathbb E(V_h-2)^k$, the exact identity
\begin{dmath}\label{sc:central-difference}
\mu_k(h)=2^k\sum_{j=0}^k(-1)^{k-j}\binom kj f_j(h)
\end{dmath}
annihilates the coefficient of $h^r$ whenever $2r<k$.
Together with \eqref{sc:leading-polynomial}, it gives
\eqref{sc:centered-asymptotics}.
For $k=2M$, subtract the exponential Taylor polynomial
through order $M-1$. Since $S_j\leq B_M$ for $j\leq2M$,
the remainder is at most
$\ee^{hB_M}(hB_M)^M/M!$; the absolute binomial sum gives
the factor $16^M$ in \eqref{sc:centered-bound}.
The normalized moments converge to the Gaussian moments.
Tightness follows from the second moment, and Gaussian
moment determinacy proves the stated distributional limit.

To obtain the ordinary cumulants, put $W_h=V_h/2$ and
expand the logarithmic moments in the binomial basis:
\begin{dmath}\label{sc:hyperedge-moments}
\ln\mathbb E W_h^n=\sum_{k=1}^n\binom nk\lambda_k(h),
\qquad {\lambda_1(h)=O(h),\quad
\lambda_k(h)=O(h^{k-1})\quad(k\geq2)}
\end{dmath}.
The orders follow from $\deg P_r\leq r+1$.
Exponentiation expresses the moment as a product of
$\ee^{\lambda_{|S|}}$ over nonempty subsets
$S\subset\{1,\ldots,n\}$.
Expanding the factors with $|S|\geq2$ as
$1+(\ee^{\lambda_{|S|}}-1)$, the moment--cumulant relation
cancels every collection that fails to connect all $n$
labels. A connected collection satisfies
$\sum_S(|S|-1)\geq n-1$, so
$\kappa_n(W_h)=O(h^{n-1})$ for $n\geq2$.
Multiplication by $2^n$ gives the assertion for $V_h$.

For Theorem~\ref{sc:aux-gevrey}, choose
\begin{dmath}\label{sc:aux-constants}
L_K={\sup_{z\in K}\left|\frac z{1-2z}\right|,
\qquad R_K=84\ee^2\max(1,16L_K^2)}
\end{dmath},
and put $D=\max(1,16L_K^2)$ and $\alpha=z/(1-2z)$.
The finite geometric identity gives
\begin{dmath}\label{sc:resolvent-centred}
H_{\ee^{-h}}(z)=\frac1{1-2z}
\sum_{k=0}^{2N-1}\alpha^k\mu_k(h)
+\alpha^{2N}\mathbb E\frac{(V_h-2)^{2N}}{1-zV_h}
\end{dmath}.
For $k<2N$, expanding \eqref{sc:central-difference}
through order $N-1$ leaves an error at most
$4^k\ee^{hB_N}(hB_N)^N/N!$.
The resulting coefficients are $F_r$ in
\eqref{sc:aux-coefficients}, first by summation for
$|2z|<1$ and then by rational continuation.
Using $|(1-2z)^{-1}|\leq C_K$ and
\eqref{sc:centered-bound}, the total error is bounded by
\begin{dmath}\label{sc:small-regime}
C_K(2N+1)D^N\ee^{hB_N}\frac{(hB_N)^N}{N!}
\end{dmath}.
If $hN\leq\ln2/14$, then $B_N\leq14N^2$ gives
$\ee^{hB_N}\leq2^N$.
The inequalities $2N+1\leq3^N$ and
$N^{2N}\leq\ee^{2N}(N!)^2$ now prove
\eqref{sc:aux-gevrey-bound} with the stated $R_K$.

The same finite-difference estimate gives
\begin{dmath}\label{sc:coefficient-bound}
{\|F_0\|_K\leq C_K,\qquad
\|F_r\|_K\leq C_K(42\ee^2D)^rr!\quad(r\geq1)}
\end{dmath}:
at order $r\geq1$, at most $2r$ centred terms contribute,
each bounded by $C_KD^rB_r^r/r!$.
Put $A_0=42\ee^2D$.
If $hN>\ln2/14$, then
$A_0^NN!h^N\geq(A_0hN/\ee)^N>1$.
Log-convexity bounds $A_0^rr!h^r$, for $0\leq r\leq N$,
by this last endpoint. Summing \eqref{sc:coefficient-bound},
using $\|H_{\ee^{-h}}\|_K\leq C_K$ and $N+1\leq2^N$,
proves \eqref{sc:aux-gevrey-bound} in the remaining regime.

\subsection{High-index colour estimates and coefficient summation}
\label{app:semiclassical-colour}

We bound \eqref{sc:barnes-remainder} exponentially in its
weighted Cauchy form, then obtain factorial bounds for
the coefficient expansion.

Write $w_0=u+\ii v$. For $T>|u|$, define
\begin{dmath}\label{sc:domain-functions}
\begin{gathered}[b]
M_T(w_0)=\max_{0\leq s\leq T}
|(1-\ee^{w_0-s})(1-\ee^{-w_0-s})|,\\
D_T(w_0)=(1-\cos v)
\left[\frac1{\ee^{T-u}-1}+\frac1{\ee^{T+u}-1}\right],\\
\Phi_T(w_0,z)
=T\ln\!\left(2|z|\ee^{2T}M_T(w_0)\right)+D_T(w_0)
\end{gathered}
\end{dmath}.
Here $M_T$ bounds the finite colour factors, while $D_T$
bounds the additional cost of complex colour. Set
\begin{dmath}\label{sc:joint-domain}
\mathcal D={
\bigcup_{T>0}\mathcal D_T,\qquad
\mathcal D_T=\bigl\{(w_0,z)\in\mathbb C\times\mathbb C^*:
|\RE w_0|<T,\ \Phi_T(w_0,z)<0\bigr\}
}
\end{dmath}.
Since $D_T\geq0$ and $M_T\geq|a(w_0)|$, this domain
satisfies $2|a(w_0)z|<1$.

\paragraph{The exact remainder.}
Write $A_h(w_0)=A_q(-w_0/h)$ and
$b_k(h,w_0)=b_k(q,-w_0/h)$. By \eqref{col:continued-J},
\begin{dmath}\label{sc:subtracted-tail}
R_{N,h}(w_0,z)
=A_h(w_0)z^N\sum_{k=0}^\infty
q^{(N+1)k}b_k(h,w_0)B_{N,q}(q^kz)
\end{dmath}.
For $Nh>|u|$, the generating identity for $b_k$ gives
\begin{dmath}\label{sc:product-penalty}
|A_h(w_0)|\sum_{k=0}^\infty
q^{(N+1)k}|b_k(h,w_0)|
\leq |a_N(h,w_0)|\mathcal Q_{N,h}(w_0)
\end{dmath},
where
\begin{dmath*}
\mathcal Q_{N,h}(w_0)=
\prod_{j=N+1}^\infty
\frac{|1-\ee^{-jh+w_0}|}{1-\ee^{-jh+u}}
\frac{|1-\ee^{-jh-w_0}|}{1-\ee^{-jh-u}}
\end{dmath*}.
Indeed, take absolute values termwise in the generating
series and split the numerator products at $N$.
Using $\ln(1+t)\leq t$ and integral comparison,
\begin{dmath*}
\begin{gathered}[b]
\ln\frac{|1-r\ee^{\ii v}|}{1-r}
\leq\frac{r(1-\cos v)}{(1-r)^2},
\qquad 0<r<1,\\
\sum_{j=N+1}^\infty
\frac{\ee^{-jh+u}}{(1-\ee^{-jh+u})^2}
\leq\frac1{h(\ee^{Nh-u}-1)}
\end{gathered}
\end{dmath*}.
Applying these bounds with $u$ and $-u$ gives
\begin{dmath}\label{sc:penalty-bound}
\ln\mathcal Q_{N,h}(w_0)\leq D_{Nh}(w_0)/h
\end{dmath}.

For any positive realization of the prescribed moments,
\begin{dmath*}
|B_{N,q}(q^kz)|\leq C_Km_N(h),
\qquad z\in K\Subset\Omega,\quad k\geq0
\end{dmath*}.
Together with
\begin{dmath*}
{|a_N(h,w_0)|\leq M_{Nh}(w_0)^N,\qquad
m_N(h)\leq2^N\ee^{h(2N^2+3N)}}
\end{dmath*},
this proves
\begin{dmath}\label{sc:large-index-bound}
|R_{N,h}(w_0,z)|
\leq C_K\exp\!\left[
\frac{\Phi_{Nh}(w_0,z)}h+3Nh\right]
\end{dmath}.
For the selected state, \eqref{sc:weighted-global-bound}
replaces $C_K$ by $5/h$, uniformly throughout $\Omega$
and on both boundary copies. 
Work first on a compact subset of a fixed $\mathcal D_T$.
If $\Phi_T\leq-\eta<0$ there and $N=\lceil T/h\rceil$,
continuity and $Nh\to T$ give
\begin{dmath}\label{sc:tail-exp}
R_{N,h}(w_0,z)=O(\ee^{-c/h})
\end{dmath}
for some $c>0$. The factor $5/h$ is absorbed by reducing
$c$. A finite cover gives the corresponding statements
on compact subsets of $\mathcal D$ and its closed-lip
version. 

For the explicit region \eqref{sc:explicit-domain},
\begin{dmath*}
\begin{gathered}[b]
M_{0.2}\leq(1-\ee^{-0.2})^2+2(\cosh0.1-1)<0.042867,\\
D_{0.2}\leq(1-\cos0.1)
\left[(\ee^{0.1}-1)^{-1}+(\ee^{0.3}-1)^{-1}\right]
<0.061782
\end{gathered}
\end{dmath*},
so $\Phi_{0.2}<-0.21089$. Using $|z|\leq2$ in
\eqref{sc:large-index-bound}, with $C_K$ replaced by
$5/h$, gives $R_{N,h}=O(\ee^{-0.1/h})$ uniformly for
all $0<|z|\leq2$, including both lips.

For real $w_0$, the penalty $D_T$ vanishes. The colour
factor increases from $-a(w_0)$ to zero on
$0\leq s\leq|w_0|$, so letting $T\downarrow|w_0|$
gives the sufficient condition
\begin{dmath}\label{sc:real-domain}
2|z|\ee^{2|w_0|}a(w_0)<1
\end{dmath}.

\paragraph{The retained coefficients.}
Fix $T$ as above. For each target $h>0$, choose
$N=\lceil T/h\rceil$ and hold this integer fixed while
expanding the finite sum. Its individual terms are entire
functions of the expansion variable $\zeta$:
\begin{dmath*}
d_m(\zeta;w_0,z)=
(\ee^{-\zeta+w_0},\ee^{-\zeta-w_0};\ee^{-\zeta})_m
m_m(\zeta)z^m
\end{dmath*}.
The Bernoulli formula and \eqref{sc:S-bounds} imply
\begin{dmath}\label{sc:complex-moment}
|m_m(\zeta)|\leq2^m
\exp\!\left[(2m^2+3m)(\RE\zeta)_+\right]
\end{dmath}.

On a compact subset of $\mathcal D_T$,
$\sup 2|z|\ee^{2T}M_T(w_0)<1$.
Choose $\delta\in(0,T]$ sufficiently small. If
$|\zeta-\zeta_0|\leq\delta/m$ and $0\leq\zeta_0\leq h$,
then, for $m<N$, all $j\zeta$, $1\leq j\leq m$, lie
in the $\delta$-neighbourhood of $[0,T]$.
Continuity of the colour factors on this tube and
\eqref{sc:complex-moment} give constants $C>0$ and
$\gamma\in(0,1)$ such that
\begin{dmath}\label{sc:disk-bound}
|d_m(\zeta;w_0,z)|\leq C\gamma^m
\quad\hbox{if}\quad
|\zeta-\zeta_0|\leq\delta/m,\quad
0\leq\zeta_0\leq h,\quad 1\leq m<N
\end{dmath}.
The moment factor contributes at most
$2^m\ee^{(2m+3)(T+\delta)}$, which can be absorbed in
the strict geometric bound by reducing $\delta$.
At $\zeta_0=0$, the same estimate holds for every $m\geq1$.

Cauchy's inequality now yields
\begin{dmath}\label{sc:cauchy-m}
\frac{|\partial_\zeta^L d_m(\zeta_0;w_0,z)|}{L!}
\leq C\gamma^m(m/\delta)^L
\end{dmath}.
Summing the integral Taylor remainders for $m<N$ gives
\begin{dmath*}
C(h/\delta)^L\sum_{m=1}^\infty m^L\gamma^m
\leq\frac{CL!h^L}{\delta^L(1-\gamma)^{L+1}}
\end{dmath*}.
The estimates at zero also prove normal convergence of
\eqref{sc:mmr-coefficients}. To replace the retained
coefficient sums by those full sums, observe that
$m\geq N$ implies $hm\geq T\geq\delta$. Hence
\begin{dmath*}
\sum_{r=0}^{L-1}\sum_{m=N}^\infty
|[\zeta^r]d_m|h^r
\leq CL(h/\delta)^L
\sum_{m=N}^\infty m^L\gamma^m
\end{dmath*}.
This has the same factorial bound after enlarging its
constant to the power $L$. Finally,
$\ee^{-c/h}\leq L!(h/c)^L$ absorbs the exact remainder.
This proves \eqref{sc:mmr-bound} for every $L\geq1$.

For the first coefficients, use
\begin{dmath*}
a_m(h,w_0)=\ee^{-hm(m+1)/2}
\prod_{j=1}^m
\bigl[-a(w_0)+2(\cosh(jh)-1)\bigr]
\end{dmath*}.
Its constant and linear coefficients are $(-a(w_0))^m$
and $-m(m+1)(-a(w_0))^m/2$, also when $a(w_0)=0$.
Combining these with \eqref{sc:first-moment-polynomial}
and summing geometric derivatives gives
\eqref{sc:mmr-first-terms}.

\subsection{Weighted density and lateral bounds}
\label{app:semiclassical-lateral}

It remains to justify the uniform weighted Cauchy bound
used above. Put $F_{N,h}(y)=\ee^{Ny}\rho_q(y)$ and
decompose it into the positive terms $f_{N,k}$ of
\eqref{rec:density-original}. With
$u_k=(h(k+3)-y)/2$, differentiation gives
\begin{dmath}\label{sc:log-curvature}
(\ln f_{N,k})''(y)
=-\frac1{4h}-\frac14\sum_{j=0}^\infty
\frac{\ee^{u_k-h(j+3/2)}}
{(1+\ee^{u_k-h(j+3/2)})^2}
\end{dmath}.
The function $g(t)=\ee^t/(1+\ee^t)^2$ has integral one
and total variation $1/2$. Comparing its lattice sum
with the integral gives
$\sum_{j\geq0}g(u-h(j+3/2))\leq h^{-1}+1/2$.
Consequently,
$(\ln f_{N,k})''\geq-h^{-1}$ for $0<h\leq1$,
independently of $N$ and $k$.

For any positive $C^2$ function $f$ of mass $M$ with
$(\ln f)''\geq-\lambda$, put $d=(\ln f)'(y)$.
The lower quadratic bound for $\ln f$ gives
\begin{dmath*}
M\geq {
f(y)\int_{\mathbb R}
\ee^{dt-\lambda t^2/2}\,\dd t
=f(y)\sqrt{2\pi/\lambda}\,
\ee^{d^2/(2\lambda)}
}
\end{dmath*}.
With $\lambda=h^{-1}$, maximize the resulting bounds for
$f$ and $|f'|=|d|f$ in $d$. Summing the component masses,
which total $m_N(h)$, gives uniformly convergent function
and derivative series, with
\begin{dmath}\label{sc:weighted-density}
{\|F_{N,h}\|_1=m_N(h),\quad
\|F_{N,h}\|_\infty\leq\frac{m_N(h)}{\sqrt{2\pi h}},\quad
\|F'_{N,h}\|_\infty
\leq\frac{m_N(h)}{h\sqrt{2\pi\ee}}}
\end{dmath}.

For the following kernel estimate, choose a bounded
planar argument $\vartheta\in[-\pi,\pi]$ with
$z=s\ee^{\ii\vartheta}$, and set $a=-\ln s$.
Outside $|y-a|\leq1$, the kernel
$(1-z\ee^y)^{-1}$ is bounded by $(1-\ee^{-1})^{-1}$.
On the central interval, put $t=y-a$ and use
\begin{dmath*}
\frac1{1-\ee^{t+\ii\vartheta}}
={
-\frac1{t+\ii\vartheta}+b(t+\ii\vartheta),\qquad
b(\zeta)=\frac12-\sum_{n=1}^\infty
\frac{2\zeta}{\zeta^2+4\pi^2n^2}}
\end{dmath*}.
The series gives $|b|<1$ on
$|\RE\zeta|\leq1$, $|\IM\zeta|\leq\pi$.
Subtract $F_{N,h}(a)$ in the singular integral and use
\begin{dmath*}
{\frac{|t|}{|t+\ii\vartheta|}\leq1,\qquad
\left|\int_{-1}^{1}
\frac{\dd t}{t+\ii\vartheta}\right|\leq\pi}
\end{dmath*}.
It follows that
\begin{dmath*}
|B_{N,q}(z)|
\leq\bigl[(1-\ee^{-1})^{-1}+1\bigr]m_N(h)
+2\|F'_{N,h}\|_\infty+\pi\|F_{N,h}\|_\infty
\end{dmath*},
and hence
\begin{dmath}\label{sc:weighted-global-bound}
\sup_{z\in\Omega}|B_{N,\ee^{-h}}(z)|
\leq\frac5h\,m_N(h),
\qquad N\geq0,\quad 0<h\leq1
\end{dmath}.
The same subtraction gives both limits $\vartheta\to0^\pm$,
including the principal-value and imaginary parts, with this
bound. It remains uniform at any $h$-dependent distance
from either lip. Substitution in \eqref{sc:subtracted-tail}
proves the lateral assertion of Theorem~\ref{sc:mmr-theorem};
the common polynomial gives \eqref{sc:exponential-jump}.

\section{Carrier reduction and all-orders comparison}\label{app:carrier-reduction}

\subsection{Gaussian reduction of the carrier}

Substitution of \eqref{rec:density-original} into
\eqref{car:density-series} gives
\begin{dmath}\label{car:positive-sum}
\mathcal C_h(w_0,1)=
\frac{A_h(w_0)}{2\sqrt{2\pi h}}
\sum_{\ell,j,k=0}^\infty
\frac{X^{\ell-j}
q^{[(\ell+j+k)^2+2(\ell+j+k)+9]/8}}
{(q;q)_\ell(q;q)_j(q;q)_k
(-q^{(\ell+j-k)/2};q)_\infty}
\end{dmath}.
After cancellation of $A_h$, all summands are positive
for real $w_0$.

Put $r=\ell+j$ and $d=(r-k)/2$. The triple-product
identity gives
\begin{dmath}\label{car:theta-elimination}
{\frac1{(-q^d;q)_\infty}
=\frac{Q(-q^{1-d};q)_\infty}{\theta_q(-q^d)},
\qquad \theta_q(z)=(q,z,q/z;q)_\infty}
\end{dmath}.
Poisson summation gives, for every real $d$,
\begin{dmath}\label{car:theta-Poisson}
\begin{gathered}[b]
\theta_q(-q^d)=\sqrt{\frac{2\pi}{h}}
\exp\left[\frac h2(d-1/2)^2\right]S_h(d),\\
S_h(d)=\sum_{n=-\infty}^\infty
\ee^{-2\pi^2n^2/h}\ee^{2\pi\ii n(d-1/2)},\qquad
\sup_{d\in\mathbb R}|S_h(d)-1|=O(\ee^{-2\pi^2/h})
\end{gathered}
\end{dmath}.
For small $h$, replacing $S_h(d)^{-1}$ by $1$ defines
$\mathcal C_h^{[0]}$ and gives a relative
$O(\ee^{-2\pi^2/h})$ error for $\mathcal C_h/A_h$,
uniformly in real colour, by positivity.
Euler's expansion of $(-q^{1-d};q)_\infty$ followed by
completion of squares gives
\begin{dmath}\label{car:two-Gaussians}
\mathcal C_h^{[0]}(w_0,1)
=\frac{A_h(w_0)Qq}{4\pi}
\sum_{\ell,j,k,p=0}^\infty
\frac{X^{\ell-j}
q^{(\ell+j-p)^2/4+(k+p+1)^2/4}}
{(q;q)_\ell(q;q)_j(q;q)_k(q;q)_p}
\end{dmath}.
All relative estimates are understood after cancellation
of $A_h$, including at its zeros.

For real $a,c$,
\begin{dmath}\label{car:Gaussian-identity}
q^{a^2/4}=\frac1{\ii\sqrt{\pi h}}
\int_{c-\ii\infty}^{c+\ii\infty}
\ee^{u^2/h-au}\,\dd u
\end{dmath}.
Applying this identity to both quadratic terms introduces
the intermediate integral
\begin{dmath}\label{car:F-integral}
F_h(y;X)=\frac1{\ii\sqrt{\pi h}}
\int_{c-\ii\infty}^{c+\ii\infty}
\frac{\ee^{u^2/h}}
{(X\ee^{-u},X^{-1}\ee^{-u},y\ee^u;q)_\infty}
\,\dd u
\end{dmath},
where $c>|w_0|$ and $|y|\ee^c<1$.
It is holomorphic for $|y|<\ee^{-|w_0|}$ and independent
of the permitted $c$: no product pole is crossed, and
the Gaussian suppresses the horizontal contour segments.
Choose the two Gaussian contours with $|w_0|<c<\sigma$.
The absolute generating sums have product arguments of
modulus less than one, so Fubini gives
\begin{dmath}\label{car:iterated-integral}
\mathcal C_h^{[0]}(w_0,1)
=\frac{A_h(w_0)Qq}{4\pi}
\frac1{\ii\sqrt{\pi h}}
\int_{\sigma-\ii\infty}^{\sigma+\ii\infty}
\frac{\ee^{v^2/h-v}}{(\ee^{-v};q)_\infty}
F_h(\ee^{-v};X)\,\dd v
\end{dmath}.

To evaluate $F_h$, let $f(u,y)$ be its integrand and
put $\eta=\ee^{-u}$. Product shifts give
\begin{dmath}\label{car:local-shift}
(q\eta-y)f(u+h,y)
=(\eta^{-1}-X-X^{-1}+\eta)f(u,y)
\end{dmath}.
For small $|y|$, integrate \eqref{car:local-shift} and
move the line at $c+h$ back to $c$ without crossing poles.
The terms in $\eta$ cancel; using
$f(u,qy)=(1-y\eta^{-1})f(u,y)$ then gives
\begin{dmath}\label{car:F-equation}
F_h(qy;X)=(1-Xy)(1-X^{-1}y)F_h(y;X)
\end{dmath}.
Holomorphy extends this identity to the full disk.

At $y=0$, the $q$-binomial theorem and
\eqref{car:Gaussian-identity} give
\begin{dmath*}
F_h(0;X)=\sum_{\ell,j=0}^\infty
\frac{X^{\ell-j}q^{(\ell+j)^2/4}}
{(q;q)_\ell(q;q)_j}
\end{dmath*}.
Group by $d=\ell-j$ and use
$(\ell+j)^2/4=\ell j+d^2/4$.
For each integer $m\geq0$, the Durfee-rectangle identity is
\begin{dmath}\label{car:Durfee}
\sum_{j=0}^\infty
\frac{q^{j(j+m)}}{(q;q)_j(q;q)_{j+m}}=Q^{-1}
\end{dmath}.
It follows by separating a partition into its maximal
$j\times(j+m)$ rectangle and the parts to its right and
below; $j=0$ accounts for partitions with at most $m$ columns.
Consequently,
\begin{dmath}\label{car:F-zero}
{F_h(0;X)=Q^{-1}\Theta_h(w_0),\qquad
\Theta_h(w_0)\defeq
\sum_{d=-\infty}^\infty\ee^{w_0d}q^{d^2/4}}
\end{dmath},
and iteration of \eqref{car:F-equation} yields
\begin{dmath}\label{car:F-evaluation}
F_h(y;X)=
\frac{\Theta_h(w_0)}{Q(Xy,X^{-1}y;q)_\infty}
\end{dmath}.

Substitute into \eqref{car:iterated-integral} and put
$v=s+h/2$. This gives the exact identity
\begin{dmath}\label{car:exact-reduced}
\mathcal C_h^{[0]}(w_0,1)
=\frac{A_h(w_0)q^{5/4}\Theta_h(w_0)}{4\pi}
\mathcal I_h(w_0)
\end{dmath}.
The outer contour can first be chosen with
$\sigma>|w_0|+h/2$; after translation, contour independence
permits any line in \eqref{car:reduced-integral} with
real part greater than $|w_0|$.
Expanding its three reciprocal products gives a convergent
sum of positive Gaussian moments, proving $\mathcal I_h>0$.
Finally, uniformly for real $w_0$,
\begin{dmath}\label{car:Theta-final}
\Theta_h(w_0)
={
\sqrt{\frac{4\pi}{h}}\ee^{w_0^2/h}
\sum_{n=-\infty}^\infty
\ee^{-4\pi^2n^2/h}\ee^{4\pi\ii n w_0/h}
=\sqrt{\frac{4\pi}{h}}\ee^{w_0^2/h}
\left[1+O(\ee^{-4\pi^2/h})\right]
}
\end{dmath}.
Together with \eqref{car:A-modular}, this proves
\eqref{car:reduction}; the factor
$q^{5/4}\ee^{h/12}=\ee^{-7h/6}$ fixes its fluctuation
normalization. Since $A_h/\mathcal T_h$ is nonvanishing,
the cancelled quotient extends through the terminating
colours.

\subsection{Uniform saddle expansion and Gaussian coefficients}
\label{app:carrier-coefficients}

Let $\mathcal K_{h,w_0}(s)$ denote the integrand in
\eqref{car:reduced-integral}. On a compact real colour
interval, the three saddle arguments $\xi,X\xi,X^{-1}\xi$
stay in a compact subset of $(0,1)$.
The factorwise inequality $|1-a\ee^{-\ii y}|\geq1-a$
gives the exact bound
\begin{dmath*}
|\mathcal K_{h,w_0}(s_*+\ii y)|
\leq\mathcal K_{h,w_0}(s_*)\ee^{-y^2/h},
\qquad y\in\mathbb R
\end{dmath*}.
It controls the whole vertical contour, including the
periodic repetitions of the product factors.

For \eqref{car:half-shift-expansion}, split the exact
series at $n=h^{-1/2}$. Below this cutoff, Taylor's theorem
for $v/(2\sinh(v/2))$ bounds the remainder by a fixed
power of $nh$; every resulting $n$-moment is summable
against the geometric factor. Above it, the geometric
tail is smaller than every power of $h$.
The same bounds hold after any fixed number of
$s$-derivatives, uniformly near the saddles.
In particular,
$\mathcal K_{h,w_0}(s_*)=
\ee^{\mathcal F_{w_0}(s_*)/h}[1+O(h)]$ uniformly.

The part $|y|>h^{2/5}$ is therefore smaller than every
relative power of $h$. On the remaining part, set
$s=s_*+\ii\sqrt h\,t$ and expand the phase and product
corrections. Taylor's theorem and the Gaussian bound
justify integration to every fixed order, uniformly in
colour. Odd Gaussian moments vanish, giving the
Poincar\'e expansion of Theorem~\ref{car:saddle-theorem}.

At zero colour, put
$\mathcal F(s)=s^2+3\operatorname{Li}_2(\ee^{-s})$ and
$s_*=-\ln\xi$. With $\langle\cdot\rangle_\delta$ the
normalized Gaussian expectation of variance $\delta^{-1}$,
the coefficients are specified by
\begin{dmath}\label{car:formal-Gaussian}
\widehat{\mathcal G}(h)=
\left\langle\exp\left[
\sum_{n=3}^\infty
\frac{\mathcal F^{(n)}(s_*)}{n!}
\ii^nh^{n/2-1}t^n
+3\sum_{m=1}^\infty
\frac{B_{2m}(1/2)}{(2m)!}h^{2m-1}
\operatorname{Li}_{2-2m}(\xi\ee^{-\ii\sqrt h\,t})
\right]\right\rangle_\delta
\end{dmath}.
Each coefficient uses finitely many Gaussian moments,
$\widehat{\mathcal G}(0)=1$, and
$\widehat{\mathcal R}(h)=\ee^{-7h/6}\widehat{\mathcal G}(h)$.
For example,
\begin{dmath}\label{car:first-G}
[h]\widehat{\mathcal G}(h)=
\frac{\mathcal F^{(4)}(s_*)}{8\delta^2}
-\frac{5\mathcal F^{(3)}(s_*)^2}{24\delta^3}
-\frac{\xi}{8(1-\xi)}
\end{dmath},
where
$\mathcal F^{(n)}(s_*)=
3(-1)^n\operatorname{Li}_{2-n}(\xi)$ for $n\geq3$.
Expanding one order further and using
$(1-\xi)^3=\xi^2$ gives \eqref{car:first-coefficients}.

For general real colour, replace $3\operatorname{Li}_\nu(\xi)$
by the sum over $\xi,X\xi,X^{-1}\xi$, and $\delta$ by
$\mathfrak d(w_0)$. These polylogarithms have nonpositive
integer orders, so the normalized coefficients are rational
in $X,\xi$. The simple saddle and the symmetry
$X\leftrightarrow X^{-1}$ give their real analyticity and
evenness in $w_0$.

\subsection{Localization of the reciprocal lattice sum}
\label{app:reciprocal-block}

Put $g(t)=\ln(1-\ee^{-t})$. Since $g$ is increasing
and negative, integral comparison gives
\begin{dmath*}
\frac1h\int_{s+h/2}^{\infty}g(t)\,\dd t+g(s+h/2)
\leq\ln(q^{1/2}\ee^{-s};q)_\infty
\leq\frac1h\int_{s+h/2}^{\infty}g(t)\,\dd t
\end{dmath*}.
Using $\int_s^\infty g(t)\,\dd t
=-\operatorname{Li}_2(\ee^{-s})$ and shifting the endpoint
to $s$ gives, uniformly for $s\geq h/2$,
\begin{dmath}\label{car:lattice-leading-bound}
\ln\left[\ee^{-s^2/h}
(q^{1/2}\ee^{-s};q)_\infty^3\right]
=-\frac{\mathcal F(s)}h+O(1+|\ln h|)
\end{dmath}.
The phase has a unique minimum $s_*>0$ and
$\mathcal F''(s)>2$. Hence the terms outside a fixed
neighbourhood of $s_*$ are exponentially smaller than
the saddle contribution, including the endpoint and
the unbounded tail.

Choose a smooth cutoff $\chi$ supported in that
neighbourhood within $(0,\infty)$ and equal to one near $s_*$.
For $\mathcal K_h$ in \eqref{car:reciprocal-kernel},
the uniform differentiated product expansion gives
\begin{dmath*}
\left\|\partial_s^k
\left[\chi(s)\ee^{\mathcal F(s_*)/h}
\mathcal K_h(s)^{-1}\right]\right\|_1
=O_k(h^{(1-k)/2})
\end{dmath*}.
Poisson summation on $s_n=h(n+1/2)$ compares the localized
sum with $h^{-1}$ times its integral. After $k\geq2$
integrations by parts, each nonzero Fourier contribution
to the normalized sum is
$O_k(h^{(k-1)/2}|m|^{-k})$.
Summing over $m\ne0$ and dividing by the principal scale
$h^{-1/2}$ gives a relative $O_k(h^{k/2})$ error.
Arbitrary $k$ yields all algebraic orders; the cutoff
errors have the phase gap established above.

The real Gaussian integral supplies
$\sqrt{2\pi h/\delta}\,\ee^{-\mathcal F(s_*)/h}$
and the fluctuation series $\widehat{\mathcal G}(-h)$,
by the formal reciprocal relation in the main text.
Finally, the eta transformation gives
\begin{dmath}\label{car:eta}
Q=\sqrt{\frac{2\pi}{h}}
\exp\left(-\frac{\pi^2}{6h}+\frac h{24}\right)
(q^\vee;q^\vee)_\infty
\end{dmath}.
Since $\mathcal F(s_*)=V+\pi^2/3$, combining the
lattice spacing, Gaussian factor and
$\ee^{h/4}Q^{-3}$ in \eqref{car:block-reciprocal} yields
\begin{dmath*}
B(h)\sim\frac{h}{2\pi\sqrt\delta}
\ee^{(\pi^2/6-V)/h}\ee^{h/8}
\widehat{\mathcal G}(-h)
\end{dmath*}.
This proves the second identity in
\eqref{car:G-normalizations} and completes
Theorem~\ref{car:reciprocal-theorem}.

\section*{Declaration of generative AI and AI-assisted technologies in the manuscript preparation process}

During the preparation of this work the author used ChatGPT (OpenAI) v6 to suggest English-language refinements and double-check the correctness of part of the calculations. After using this tool, the author reviewed and edited the content as needed and takes full responsibility for the content of the published article.

\begingroup
\small
\raggedright
\setlength{\bibsep}{4.5pt}
\bibliographystyle{unsrtnat}
\bibliography{AUF_Habiro_5_2.bib}

@misc{RicciAUF,
  author = {Ricci, R.},
  title = {{A Resurgent Analytic Framework for Indicial Umbral
            Calculus via Mellin--Barnes and Borel--Laplace Theories}},
  year = {2026},
  note = {Preprint arXiv:2606.11134v2.
          Submitted to \emph{Axioms}},
  url = {https://arxiv.org/abs/2606.11134v2}
}

@book{ParisKaminski2001,
  author    = {Paris, R.~B. and Kaminski, D.},
  title     = "{Asymptotics and Mellin--Barnes Integrals}",
  publisher = {Cambridge University Press},
  year      = {2001},
  doi       = {10.1017/CBO9780511546662}
}

@misc{NIST:DLMF,
  year         = {2026},
  key          = {{\relax DLMF}},
  title        = {{NIST Digital Library of Mathematical Functions}},
  howpublished = {\url{https://dlmf.nist.gov/}, Release 1.2.7 of 2026-06-15},
  url          = {https://dlmf.nist.gov/},
  note         = {F.~W.~J. Olver, A.~B. {Olde Daalhuis}, D.~W. Lozier,
                  B.~I. Schneider, R.~F. Boisvert, C.~W. Clark,
                  B.~R. Miller, B.~V. Saunders, H.~S. Cohl,
                  and M.~A. McClain, eds.}
}

@misc{KMM2026,
  author        = {Kashaev, R. and Mangazeev, V. and Mari{\~n}o, M.},
  title         = {{Analytic quantum invariants}},
  year          = {2026},
  eprint        = {2610.24247},
  archivePrefix = {arXiv},
  note          = {Preprint arXiv:2610.24247},
  url           = {https://arxiv.org/abs/2610.24247}
}

@misc{AUFResurgence,
  author        = {Ricci, R.},
  title         = {{Resurgence without the Borel Plane: Mellin--Barnes Summation and Analytic Stokes Reconstruction}},
  year          = {2026},
  eprint        = {2611.17352},
  archivePrefix = {arXiv},
  note          = {Preprint arXiv:2611.17352}}

@article{Habiro2002,
  author        = {Habiro, K.},
  title         = {{On the quantum $sl_2$ invariants of knots and integral homology spheres}},
  journal       = {Geometry \& Topology Monographs},
  volume        = {4},
  pages         = {55--68},
  year          = {2002},
  url           = {https://msp.org/gtm/2002/04/gtm-2002-04-005p.pdf}
}

@incollection{Witten2011,
  author        = {Witten, E.},
  title         = {{Analytic Continuation of Chern--Simons Theory}},
  booktitle     = {Chern--Simons Gauge Theory: 20 Years After},
  series        = {AMS/IP Studies in Advanced Mathematics},
  volume        = {50},
  pages         = {347--446},
  publisher     = {American Mathematical Society},
  year          = {2011},
  eprint        = {1001.2933},
  archivePrefix = {arXiv},
  url           = {https://arxiv.org/abs/1001.2933}
}

@article{GaroufalidisLe2011,
  author = {Garoufalidis, S. and L\^e, Th.~T.~Q.},
  title = {{Asymptotics of the colored Jones function of a knot}},
  journal = {Geometry \& Topology},
  volume = {15},
  pages = {2135--2180},
  year = {2011},
  doi = {10.2140/gt.2011.15.2135}
}

@article{Witten1989,
  author = {Witten, E.},
  title = {{Quantum field theory and the Jones polynomial}},
  journal = {Communications in Mathematical Physics},
  volume = {121},
  pages = {351--399},
  year = {1989},
  doi = {10.1007/BF01217730}
}

@article{GGM2023,
  author = {Garoufalidis, S. and Gu, J. and Mari{\~n}o, M.},
  title = {{Peacock patterns and resurgence in complex Chern--Simons theory}},
  journal = {Research in the Mathematical Sciences},
  volume = {10},
  number = {3},
  pages = {29},
  year = {2023},
  doi = {10.1007/s40687-023-00391-1},
  eprint = {2012.00062},
  archivePrefix = {arXiv},
  url = {https://doi.org/10.1007/s40687-023-00391-1}
}

@article{GGMnW2025,
  author = {Garoufalidis, S. and Gu, J. and Mari{\~n}o, M. and Wheeler, C.},
  title = {{Resurgence of Chern--Simons theory at the trivial flat connection}},
  journal = {Communications in Mathematical Physics},
  volume = {406},
  number = {1},
  pages = {20},
  year = {2025},
  doi = {10.1007/s00220-024-05149-6},
  eprint = {2111.04763},
  archivePrefix = {arXiv},
  url = {https://doi.org/10.1007/s00220-024-05149-6}
}

@incollection{GK2021,
  author = {Garoufalidis, S. and Kashaev, R.},
  title = {{Resurgence of Faddeev's quantum dilogarithm}},
  booktitle = {Topology and Geometry: A Collection of Essays Dedicated to Vladimir G. Turaev},
  editor = {Papadopoulos, Athanase},
  series = {IRMA Lectures in Mathematics and Theoretical Physics},
  volume = {33},
  pages = {257--271},
  publisher = {EMS Press},
  year = {2021},
  doi = {10.4171/IRMA/33-1/14},
  url = {https://doi.org/10.4171/IRMA/33-1/14}
}

@article{Zhang1999,
  author  = {Zhang, Ch.},
  title   = {D{\'e}veloppements asymptotiques
             {$q$-Gevrey} et s{\'e}ries {$Gq$-sommables}},
  journal = {Annales de l'Institut Fourier},
  volume  = {49},
  number  = {1},
  pages   = {227--261},
  year    = {1999},
  doi     = {10.5802/aif.1672}
}

@article{Masbaum2003,
  author        = {Masbaum, G.},
  title         = {{Skein-theoretical derivation of some formulas of Habiro}},
  journal       = {Algebraic \& Geometric Topology},
  volume        = {3},
  pages         = {537--556},
  year          = {2003},
  doi           = {10.2140/agt.2003.3.537},
  eprint        = {math/0306345},
  archivePrefix = {arXiv}
}

@article{GaroufalidisKashaev2017,
  author        = {Garoufalidis, S. and Kashaev, R.},
  title         = {{From state integrals to $q$-series}},
  journal       = {Mathematical Research Letters},
  volume        = {24},
  number        = {3},
  pages         = {781--801},
  year          = {2017},
  doi           = {10.4310/MRL.2017.v24.n3.a8},
  eprint        = {1304.2705},
  archivePrefix = {arXiv}
}

@misc{FantiniWheeler2024,
  author        = {Fantini, V. and Wheeler, C.},
  title         = {{Summability for State Integrals of hyperbolic knots}},
  year          = {2024},
  eprint        = {2410.20973},
  archivePrefix = {arXiv},
  primaryClass  = {math.GT},
  note          = {Preprint arXiv:2410.20973},
  url           = {https://arxiv.org/abs/2410.20973}
}
\endgroup
\end{document}